\documentclass[11pt]{amsart}
\usepackage{amsthm,amsmath,amsfonts,amssymb,amscd,mathrsfs,graphicx,cases,yhmath,url,extarrows,indentfirst}
\usepackage{hyperref,supertabular}
\usepackage{aliascnt}
\numberwithin{equation}{section}
\usepackage{tikz}
\usetikzlibrary{arrows, automata, backgrounds, calendar, chains, decorations, intersections, matrix, mindmap, patterns, petri, positioning, shadows, shapes, shapes.geometric,trees,shadings, decorations.markings,hobby}

\usepackage[nopostdot]{glossaries}
 \newglossarystyle{mysuper}{%
  \setglossarystyle{super}
      {\tablehead{}\tabletail{}%
       \begin{supertabular}{rp{\glsdescwidth}}}%
      {\end{supertabular}}%
}
\setglossarystyle{mysuper}
\makeindex

\newcommand{\Res}{{\operatorname{Res}}} 

\makeatletter
\newif\ifskipnexttoc
\let\amsart@tocwrite\@tocwrite
\def\@tocwrite#1{%
  \ifskipnexttoc
    \global\skipnexttocfalse
    \expandafter\@gobbletwo
  \else
    \expandafter\amsart@tocwrite
  \fi
  {#1}%
}

\makeatother

\newcommand{\Crit}{\operatorname{Crit}}
\newcommand{\Hess}{\operatorname{Hess}}

\newtheorem{thm}{Theorem}[section]
\newtheorem{lm}[thm]{Lemma}
\newtheorem{prop}[thm]{Proposition}
\newtheorem*{metriclemma}{Lemma}
\newtheorem{crl}[thm]{Corollary}

\theoremstyle{definition}

\newtheorem{ex}[thm]{Example}
\theoremstyle{remark}

\makeatletter
\newcommand*{\glsgobblenumber}[1]{}
\newcommand*{\glsaddnopage}[2][]{%
  \glsdoifexists{#2}%
  {%
    \def\@glsnumberformat{glsgobblenumber}
    \edef\@gls@counter{\csname glo@#2@counter\endcsname}%
    \setkeys{glossadd}{#1}%
    \@gls@saveentrycounter
    \@do@wrglossary{#2}%
  }%
}
\makeatother

\title[From $tt^*$ bundles to Frobenius manifolds]{From $tt^*$ bundles to Frobenius manifolds via holomorphic limits}
\date{\today}
\author{Huijun Fan}
\address{School of Mathematics and Statistics, Wuhan University, Wuhan, Hubei, China}
\email{fanhuijun@whu.edu.cn, fanhj@math.pku.edu.cn}
\thanks{The first author was supported
by NSFC 12425102. The third author was
supported by NSFC 12690010, NSFC 12690013 and 2026AFA008 (NSF of Hubei Province).}

\author{Jieran Wang}
\address{School of Mathematics, Sun Yat-sen University, Guangzhou, Guangdong, China}
\email{wangjr88@mail.sysu.pku.edu.cn}

\begin{document}

\begin{abstract}
    In this paper we study the relation between the $tt^*$ geometry of a Landau--Ginzburg model and the Frobenius structure on the deformation space of its superpotential.
    By multiplying the superpotential by a complex parameter $\tau$, we obtain a family of $tt^*$ connections.
    We first consider $\tau$ and $\bar\tau$ as independent variables and study the limit as the latter tends to zero.
    For weighted homogeneous singularities with positive deformation weights, we prove the existence of this holomorphic limit under suitable regularity, harmonic comparison and flatness assumptions at small nonzero scales.
    We show that the class of the standard volume form is parallel for the limiting connection and yields the Frobenius structure associated with a primitive form.

    We also study the semi-classical limit as $|\tau|$ tends to infinity.
    Under uniform Morse and growth conditions on a complete K\"ahler manifold, we obtain an exponential estimate for the remainder in the normalized $tt^*$ metric and its first derivatives.
    We give a criterion for the two limiting Chern connections to coincide and show that they differ already for the universal unfolding of a cubic polynomial.
\end{abstract}
\maketitle

\section{Introduction}\label{sec:intro}

In the study of mirror symmetry, one of the fundamental problems concerning the Landau--Ginzburg B-model is to understand the geometry of the deformation space of the superpotential.
Let $M$ be a K\"ahler manifold and $f$ a holomorphic function on $M$.
Consider a deformation $F(z,t)=f_t(z)$ of $f$, where $t$ varies in a complex manifold $S$.
There are two closely related constructions associated with this deformation.

The first one arises from the $tt^*$ geometry introduced by Cecotti and Vafa \cite{CV}.
In the analytic approach developed by Fan \cite{FanSpec}, the space of states of the Landau--Ginzburg (LG) model $(M,f_t)$ is realized as the space of twisted harmonic forms of middle degree.
Under suitable assumptions, these spaces form a vector bundle over $S$, called the Hodge bundle.
The $L^2$ inner product induces a Hermitian metric on this bundle.
On the other hand, for a tangent vector $X$ of $S$, multiplication by $Xf_t$ followed by harmonic projection defines the action of the Higgs field.
The Chern connection of the Hermitian metric, together with the Higgs field and its adjoint, gives rise to a flat connection on the Hodge bundle.

The second construction comes from singularity theory.
Suppose that $f$ has an isolated critical point and that $F$ is a universal unfolding of $f$.
Then the Kodaira--Spencer map identifies the tangent space of $S$ at $t$ with the Milnor ring of $f_t$.
In particular, the multiplication in the Milnor ring induces a multiplication on the tangent bundle of $S$.
By choosing a primitive form in the sense of K.~Saito \cite{Sai,LLS}, one further obtains a flat metric compatible with this multiplication and hence a Frobenius manifold in the sense of Dubrovin \cite{Dub}.

A natural question is how to recover the flat metric and the flat coordinates of the Frobenius manifold from the $tt^*$ geometry of the LG model.
In \cite[Section~4.7]{FanSpec}, Fan constructed a Frobenius structure by means of a primitive vector associated with oscillatory integrals.
In this paper we study this question by considering the dependence of the $tt^*$ connection on a complex parameter.

To explain our construction, let us recall the role of a primitive section in the construction of Hertling and Manin \cite{HM}.
Given a section of the bundle of states, we let all the infinitesimal deformations of $f_t$ act on this section.
If the resulting map is an isomorphism, we can identify the bundle of states with the tangent bundle of $S$.
In order to obtain flat coordinates in this way, we need a flat holomorphic connection for which the chosen section is parallel.
However, a parallel section of the $tt^*$ connection is in general not holomorphic with respect to the holomorphic structure of the Hodge bundle.

Now consider the family of superpotentials $f_{\tau,t}=\tau f_t$, where $\tau\in\mathbb C^*$.
Since $f_t$ and $\tau f_t$ have the same Jacobian ideal, we can use the same Jacobi bundle to describe their spaces of states.
Denote by $g_\tau$ the induced Hermitian metric, by $D_\tau$ its Chern connection and by $C_{0,X}$ multiplication by the class of $Xf_t$.
Then the $tt^*$ connection along $S$ is given by
\begin{equation*}
    \mathscr D_{\tau,\bar\tau}
    =D_\tau+\tau C_0+\bar\tau C_0^{\dagger_{g_\tau}},
\end{equation*}
where $C_0^{\dagger_{g_\tau}}$ denotes the adjoint of $C_0$ with respect to $g_\tau$.
There are two natural limiting procedures for this family.
We first describe their geometric meanings.

\medskip
\noindent\emph{The semi-classical limit.}
Suppose that all the critical points $p_k$ of $f_t$ are Morse.
As $r=|\tau|$ tends to infinity, the twisted harmonic forms concentrate near the critical points.
This phenomenon is closely related to the Witten deformation of the de Rham complex (see also \cite[Theorem~4.27]{FanSpec}).
In order to compute the $tt^*$ metric, we choose a holomorphic volume form near the critical points and consider the basis of states whose $k$th element takes the value $1$ at $p_k$ and $0$ at the other critical points.
Let $G_\tau$ be the matrix of $g_\tau$ in this basis and $h_k$ the Hessian determinant of $f_t$ at $p_k$ in volume coordinates.
Under the growth conditions of Theorem~\ref{thm:tt-matrix}, we prove that
\begin{equation*}
    \frac{r^n}{(2\pi)^n}G_\tau
    =\operatorname{diag}(|h_k|^{-1})+O(e^{-cr}).
\end{equation*}
Under the uniform assumptions of Theorem~\ref{thm:differentiable}, the same exponential estimate holds for the first derivatives of the remainder with respect to the deformation parameters and for its derivative with respect to $\log r$.
It follows that the Chern connection along $S$ converges to $D_\infty=d-\tfrac12\operatorname{diag}(d\log h_k)$.
For the corresponding normalized bilinear pairing we obtain the diagonal entries $1/h_k$ already at finite scale (Theorem~\ref{thm:eta-exact}).

\medskip
\noindent\emph{The holomorphic limit.}
We now return to the problem of constructing a flat holomorphic connection.
We would like to eliminate the adjoint term $\bar\tau C_0^{\dagger_{g_\tau}}$ in $\mathscr D_{\tau,\bar\tau}$ while keeping the Higgs field $\tau C_0$.
The difficulty is that the Higgs field itself tends to zero as $\tau$ tends to zero.
This suggests that we consider $\tau$ and $\bar\tau$ as independent complex variables.
Denoting the second variable by $\sigma$, we fix $\tau\ne0$ and study the existence of the limit
\begin{equation*}
    \lim_{\sigma\to0}\mathscr D_{\tau,\sigma}
    =\nabla^+_\tau=D_0+\tau C_0 .
\end{equation*}
We call this limit the \emph{holomorphic boundary} of the family of $tt^*$ connections.
Notice that $r$ is continued as a branch of $(\tau\sigma)^{1/2}$.
Thus $r$ tends to zero when $\sigma$ tends to zero with $\tau$ fixed.
In particular, the semi-classical expansion alone does not determine the holomorphic boundary.

How can we obtain a primitive section from this limit?
Fix a point of $S$ and a state at this point.
Let $\zeta_{\tau,\sigma}$ be the parallel section of $\mathscr D_{\tau,\sigma}$ with this initial value.
Under the assumptions of Theorem~\ref{thm:boundary}, its limit $\zeta_\tau$ as $\sigma$ tends to zero is parallel with respect to $\nabla_\tau^+$ and depends holomorphically on $\tau$ even at $\tau=0$.
In particular, we obtain a section
\begin{equation*}
    \zeta_0=\lim_{\tau\to0}\lim_{\sigma\to0}\zeta_{\tau,\sigma}.
\end{equation*}
Writing $\zeta_\tau=\zeta_0+\tau\zeta^{[1]}+\cdots$ gives
\begin{equation*}
    D_0\zeta_0=0,\qquad
    D_{0,X}\zeta^{[1]}=-C_{0,X}\zeta_0=:\mathbb I(X).
\end{equation*}
The first equation shows that $\zeta_0$ is parallel with respect to $D_0$.
The second one gives the infinitesimal period map $\mathbb I$ associated with $\zeta_0$.
We call $\zeta_0$ a \emph{primitive section} if $\mathbb I$ is an isomorphism.

\medskip
\noindent\emph{The Frobenius manifold.}
In this case we can use $\mathcal I=\mathbb I^{-1}$ to identify the bundle of states with the tangent bundle of $S$.
Under the compatibility conditions of Theorem~\ref{thm:frobenius}, the bilinear pairing on the states induces the Frobenius metric, and the connection $\nabla_\tau^+$ induces the deformed flat connection $\nabla^{\rm F}-\tau L$, where $L_XY=X\circ Y$.
In particular, the components of $\zeta^{[1]}$ in a $D_0$-parallel frame give a system of flat coordinates on $S$.
We also discuss the Euler field, the formal version of this construction and the additional conditions under which the Hermitian metric induces a CDV structure on $S$.

\medskip
\noindent\emph{Application to LG models.}
For a universal unfolding, the Kodaira--Spencer map is an isomorphism.
Hence an initial state gives rise locally to a primitive section if and only if it represents a unit in the Milnor ring.
It remains to prove the existence of the holomorphic boundary and to determine which primitive section corresponds to a given primitive form.

For a weighted homogeneous singularity with all the deformation parameters of positive weights, we solve these problems under the finite-scale assumptions of Theorem~\ref{thm:weighted-boundary}.
Using the homogeneity of the superpotential, we determine which terms in the Chern connection contribute to the holomorphic limit.
In particular, the class of the standard volume form is $D_0$-parallel.
We then identify the induced Frobenius structure with the one given by the primitive form, up to our sign convention for the multiplication (Theorem~\ref{thm:primitive-form}).

The paper is organized as follows.
In Section~\ref{sec:prelim} we recall the construction of the $tt^*$ bundle associated with a deformation of an LG model.
In Sections~\ref{sec:primitive} and~\ref{sec:frobenius} we study the holomorphic boundary and the pullback by a primitive section.
We apply this construction to weighted homogeneous singularities in Section~\ref{sec:LG}.
In Section~\ref{sec:holim} we study the semi-classical limit on a complete K\"ahler manifold.
Finally, in Section~\ref{sec:examples} we compare $D_0$ and $D_\infty$ on the same Jacobi bundle.
When $D_0$ preserves the residue pairing, the two connections coincide if and only if $D_0$ preserves the line corresponding to each critical point.
This condition holds for quadratic potentials and fails for the cubic unfolding.

\section{Deformations and families of \texorpdfstring{$tt^*$}{tt*} bundles}\label{sec:prelim}

\subsection{Infinitesimal deformations and states}

In this section we recall how a deformation of the superpotential gives rise to a family of $tt^*$ bundles.
We begin with the description of the infinitesimal deformations in terms of the Milnor ring.
We then realize the corresponding cohomology classes by twisted harmonic forms and study the dependence of the induced metric and connection on the scaling parameter.

Let $M$ and $S$ be complex manifolds with $\dim_{\mathbb C}M=n$.
Consider a holomorphic mapping
\begin{equation*}
    F:M\times S\longrightarrow\mathbb C,\qquad (z,t)\longmapsto f_t(z).
\end{equation*}
For each $t\in S$, we regard $f_t$ as the superpotential of an LG model on $M$.
As $t$ varies in $S$, we obtain a family of holomorphic functions on $M$.
In order to describe the infinitesimal deformations of $f_t$, we first consider those induced by changes of coordinates on $M$.

Fix $t\in S$ and an isolated critical point $p$ of $f_t$.
In local holomorphic coordinates $z_1,\ldots,z_n$ at $p$, a change $z_j\mapsto z_j+\varepsilon b_j(z)$ with $\varepsilon^2=0$ changes $f_t$ by $\varepsilon\sum_j b_j\partial_{z_j}f_t$.
Thus the infinitesimal changes arising from changes of coordinates form the Jacobian ideal
\begin{equation*}
    J_{f_t,p}=(\partial_{z_1}f_t,\ldots,\partial_{z_n}f_t)
    \subset\mathcal O_{M,p}.
\end{equation*}
Here $\mathcal O_{M,p}$ is the ring of germs of holomorphic functions at $p$.
The quotient $R_{f_t,p}=\mathcal O_{M,p}/J_{f_t,p}$ is the local Milnor ring, also called the Jacobi algebra.
If $f_t$ has only finitely many critical points, we define its Milnor ring and Milnor number respectively by
\begin{equation*}
    R_{f_t}=\bigoplus_{p\in\Crit(f_t)}R_{f_t,p},\qquad
    \mu_{f_t}=\dim_{\mathbb C}R_{f_t}.
\end{equation*}
In the following we restrict ourselves to an open subset of $S$ over which the relative critical scheme of $F$ is finite and flat of degree $\mu$.
Then the direct image of its structure sheaf is a locally free sheaf of algebras of rank $\mu$ on $S$, with fiber $R_{f_t}$ at $t$.

Let $X\in T_t^{1,0}S$.
Differentiating $F$ in the direction of $X$, we obtain a holomorphic function $Xf_t$ on $M$.
By the above discussion, its class in $R_{f_t}$ describes the infinitesimal deformation modulo changes of coordinates.
In this way we obtain the Kodaira--Spencer map
\begin{equation*}
    T_t^{1,0}S\longrightarrow R_{f_t},\qquad X\longmapsto[Xf_t].
\end{equation*}
For example, let $f_*$ have an isolated singularity and let $\phi_1,\ldots,\phi_\mu$ represent a basis of its Milnor ring.
For the unfolding $f_t=f_*+\sum_i t^i\phi_i$, the Kodaira--Spencer map sends $\partial_{t^i}$ to $[\phi_i]$.
Hence it is an isomorphism at the origin and remains so in a neighborhood of the origin.

In order to relate the Milnor ring to the space of harmonic forms, we consider the Koszul complex of holomorphic forms on $M$ with differential $df_t\wedge$.
Here and below $df_t$ denotes the differential in the $M$ directions.
Off the critical set, contraction with a local vector field $W$ satisfying $df_t(W)=1$ contracts this complex.
Its top cohomology is therefore supported on the critical set.
Taking the direct image of the top cohomology sheaf under the projection onto $S$, we obtain a holomorphic vector bundle $H_0$ over $S$.
The space of states at $t$ is the fiber of $H_0$ given by
\begin{equation*}
    H_{0,t}=\bigoplus_{p\in\Crit(f_t)}
    \Omega^n_{M,p}/(df_t\wedge\Omega^{n-1}_{M,p}).
\end{equation*}
Locally over $S$, choose a nowhere vanishing holomorphic $n$-form $\Omega$ near the critical set.
In local coordinates such that $\Omega=dz_1\wedge\cdots\wedge dz_n$, we have $df_t\wedge\Omega^{n-1}_{M,p}=J_{f_t,p}\Omega$.
Thus multiplication by $\Omega$ identifies $R_{f_t}$ with $H_{0,t}$.
Under this identification the unit of the Milnor ring corresponds to the class $\mathbf 1=[\Omega]$.
For simplicity we often write $[a]$ for $[a\Omega]$.
The Milnor ring acts naturally on $H_{0,t}$.
Composing this action with the Kodaira--Spencer map, we obtain an endomorphism $C_{0,X}$ of $H_{0,t}$ for each $X\in T_t^{1,0}S$.
On the other hand, the Grothendieck residue defines a symmetric bilinear pairing $\eta_0$ on $H_{0,t}$.
In the above coordinates these two operations are given by
\begin{align}
    C_{0,X}[a\Omega]&=[(Xf_t)a\Omega],\label{eq:milnor-action}\\
    \eta_0([a\Omega],[b\Omega])&=
    \sum_{p\in\Crit(f_t)}\Res_p
    \frac{ab\,\Omega}{\partial_{z_1} f_t\cdots\partial_{z_n} f_t}.
    \label{eq:residue}
\end{align}
By local residue duality, $\eta_0$ is nondegenerate.
It follows from the commutativity of the Milnor ring that $C_{0,X}$ is symmetric with respect to $\eta_0$.

In particular, suppose that all the critical points of $f_t$ are Morse.
Locally we can label them by $p_1(t),\ldots,p_\mu(t)$.
Since the local Milnor ring at each $p_k(t)$ is one-dimensional, the map $[a]\mapsto(a(p_1),\ldots,a(p_\mu))$ identifies $R_{f_t}$ with $\mathbb C^\mu$.
Let $e_k$ be the unique class with value $1$ at $p_k$ and $0$ at every other critical point.
The sections $e_1\Omega,\ldots,e_\mu\Omega$ form the \emph{evaluation frame}.
Put
\begin{equation*}
    u_k=f_t(p_k),\qquad
    h_k=\det\left(\frac{\partial^2 f_t}{\partial z_i\partial z_j}(p_k)\right)_{i,j=1}^n
\end{equation*}
in volume coordinates.
Since the Jacobian determinant of a change of volume coordinates is one, the transformation law of the Hessian at a critical point implies that $h_k$ is well defined.
By the formula for the residue at a simple zero, the matrix of $\eta_0$ in the evaluation frame $(e_k\Omega)_k$ is diagonal with entries $1/h_k$.
Moreover, differentiating $u_k=f_t(p_k(t))$ and using $df_t(p_k)=0$, we obtain $Xu_k=(Xf_t)(p_k)$.
Consequently the matrix of $C_0$ in the same frame is $\operatorname{diag}(du_k)$.

\subsection{Harmonic representatives}

So far we have described an element of $H_{0,t}$ by the germs of holomorphic $n$-forms at the critical points of $f_t$.
We now consider the problem of representing such an element by a global $L^2$ harmonic form on $M$.

Let $M$ be equipped with a complete K\"ahler metric.
For $\tau\in\mathbb C^*$, consider the superpotential $f_{\tau,t}=\tau f_t$ and put $r=|\tau|$.
Define the twisted Dolbeault operator and the corresponding twisted Laplacian on $L^2(\Lambda^\bullet(M))$ by
\begin{equation*}
    \bar\partial_{\tau f_t}=\bar\partial+\tau\,df_t\wedge,\qquad
    \Delta_{\tau f_t}=(\bar\partial_{\tau f_t}+\bar\partial_{\tau f_t}^{\dagger})^2.
\end{equation*}
Here $\bar\partial$ acts on $M$ and $\dagger$ denotes the Hilbert adjoint of the closed differential.
The identity $\bar\partial_{\tau f_t}^2=0$ follows from holomorphicity.
The harmonic space $\mathcal H_{\tau f_t}=\ker\Delta_{\tau f_t}$ consists of forms killed by $\bar\partial_{\tau f_t}$ and its adjoint.
When its middle-degree part varies smoothly with constant rank, the spaces $\mathcal H_{\tau f_t}^n$ form the Hodge bundle $\mathscr H_{\tau F}\to S$.

Let $\alpha\in\mathcal H_{\tau f_t}^n$.
In general $\alpha$ has components of different bidegrees.
To associate a Koszul cohomology class with $\alpha$, we restrict it to a sufficiently small coordinate ball centered at a critical point.
Since $\bar\partial_{\tau f_t}\alpha=0$, the component of highest antiholomorphic degree is $\bar\partial$-closed.
If this degree is positive, the Dolbeault lemma allows us to eliminate the component by subtracting a $\bar\partial_{\tau f_t}$-exact form.
Repeating this procedure, we obtain a holomorphic $n$-form on the ball.
Taking its class at each critical point gives an element of $H_{0,t}$.
Independence of the choices follows from the Dolbeault resolution of the Koszul complex.
Multiplying $df_t$ by $\tau\ne0$ does not change that quotient.
We shall say that the \emph{harmonic comparison} holds if the above map gives a holomorphic isomorphism from $\mathscr H_{\tau F}$, endowed with the holomorphic structure induced by harmonic projection, to $H_0$.
Notice that the holomorphic form $a\Omega$ representing a class $[a\Omega]$ need not be square integrable on $M$.
It is by means of the harmonic representatives $\alpha,\beta$ that we define the Hermitian metric on $H_0$,
\begin{equation*}
    g_\tau(\alpha,\beta)=\int_M\alpha\wedge *\bar\beta.
\end{equation*}

Let $P_0$ denote the orthogonal projection onto $\mathcal H_{\tau f_t}^n$.
For a family of harmonic forms we can differentiate with respect to $t$ and then take the harmonic projection.
Similarly, we can multiply a harmonic form by $\tau Xf_t$ and project the resulting form onto the harmonic space.
Whenever these operations are defined, we denote them by $P_0\partial_X$ and $P_0m_{\tau Xf_t}$, respectively.
Under the harmonic comparison, the latter is precisely the action of $\tau C_{0,X}$ defined by \eqref{eq:milnor-action}.

For the strong polynomial deformations in \cite[Theorem~2.11]{FLY1}, these operators give the connection and the Higgs field of the $tt^*$ structure.
We recall the corresponding equations in a more general setting.

\subsection{The scaled family on a vector bundle}

Throughout, Hermitian metrics are linear in their first argument.
Let $g$ be such a metric on a holomorphic bundle over $S$, let $D$ be its Chern connection, and let $C$ be an endomorphism-valued $(1,0)$-form.
Write $C^\dagger$ for its $g$-adjoint $(0,1)$-form, $d_D$ for the exterior covariant derivative, and $F_D$ for the curvature.
Brackets of endomorphism-valued one-forms denote the graded commutator.
In a holomorphic frame we use column vectors, and a Hermitian metric with Gram matrix $G$ is $g(a,b)=a^TG\bar b$.
Write $\theta$ for the matrix of the Chern connection and $M^\dagger$ for the adjoint of an endomorphism with matrix $M$.
The metric identity and the defining equality $g(Ma,b)=g(a,M^\dagger b)$ give
\begin{equation*}
    \theta=(\partial G\,G^{-1})^T,\qquad
    M^\dagger=(G^T)^{-1}\bar M^T G^T .
\end{equation*}
Here $\partial$ acts along the holomorphic base variables.

The harmonic bundle equations along $S$ are
\begin{equation}\label{eq:ttstar-eq}
    d_D C=d_D C^\dagger=0,\qquad C\wedge C=C^\dagger\wedge C^\dagger=0,
    \qquad F_D+[C,C^\dagger]=0 .
\end{equation}
The curvature of $D+\lambda C+\lambda^{-1}C^\dagger$ is a Laurent polynomial in $\lambda$ with the left-hand sides of \eqref{eq:ttstar-eq} as its coefficients.
Thus \eqref{eq:ttstar-eq} is equivalent to flatness for every $\lambda\in\mathbb C^*$.

A real structure is an antilinear involution $\kappa$ with $D\kappa=0$ and $g(\kappa a,\kappa b)=\overline{g(a,b)}$.
In a $tt^*$ bundle we also require $C^\dagger=\kappa C\kappa$, with conjugation of the form variable understood.
Consequently $\eta(a,b)=g(a,\kappa b)$ is symmetric, $D$-parallel and makes the Higgs action symmetric.

Let us return to the family of superpotentials $\tau f_t$.
The harmonic comparison allows us to regard the metrics $g_\tau$ for different values of $\tau$ as Hermitian metrics on the same holomorphic bundle $H_0$.
Moreover, the corresponding Higgs fields are all obtained by multiplying $C_0$ by $\tau$.

Motivated by this example, we consider a fixed holomorphic vector bundle $H_0\to S$.
By a \emph{scaled family} we mean a family of holomorphic identifications of the bundles of states with $H_0$, together with harmonic bundle structures $(g_\tau,D_\tau,\tau C_0)$ on $H_0$, where $C_0$ is independent of $\tau$.
We specify the real structures whenever they are needed.
Notice that the parameter $\tau$ plays a different role from the spectral parameter $\lambda$ introduced above.
When $\lambda$ varies, the Hermitian metric is fixed, whereas a change of the superpotential from $f_t$ to $\tau f_t$ in general changes the metric itself.
We use $D_\tau$ for the full Chern connection, with components $D_\tau^{1,0}$ and $D_\tau^{0,1}$.
At $\lambda=1$ the flat connection along $S$ is
\begin{equation}\label{eq:CV-family}
    \mathscr D_{\tau,\bar\tau}=D_\tau+\tau C_0+\bar\tau C_0^{\dagger_{g_\tau}} .
\end{equation}
We take all curvatures and covariant derivatives along $S$ unless a scale differential is displayed explicitly.
The $(0,1)$-part of $D_\tau$ defines the given holomorphic structure on $H_0$.
Since $\mathscr D_{\tau,\bar\tau}$ is flat, its $(0,1)$-part also defines a holomorphic structure on the same smooth bundle.
The difference between the two operators is $\bar\tau C_0^{\dagger_{g_\tau}}$.
It is this term that prevents a parallel section of $\mathscr D_{\tau,\bar\tau}$ from being holomorphic in general with respect to the given holomorphic structure.

\subsection{Holomorphic data for the construction of a Frobenius manifold}

Before studying the limit of \eqref{eq:CV-family}, we describe the structures on $H_0$ which will be used to construct a Frobenius manifold on $S$.
Let $D_0$ be a flat holomorphic connection on $H_0$, $C_0$ a holomorphic endomorphism-valued one-form and $\eta_0$ a nondegenerate symmetric holomorphic bilinear pairing.
For a tangent vector $X$, write $C_{0,X}=C_0(X)$.
The pullback construction uses the following compatibility conditions
\begin{equation}\label{eq:holomorphic-eq}
    \begin{gathered}
        d_{D_0}C_0=0,\qquad C_0\wedge C_0=0,\qquad D_0\eta_0=0,\\
        \eta_0(C_{0,X}a,b)=\eta_0(a,C_{0,X}b)
    \end{gathered}
\end{equation}
for all $X$ and all fiber vectors $a,b$.
In a $D_0$-parallel bundle frame over a coordinate chart $(t^i)$, the first equation gives $\partial_i C_{0,j}=\partial_j C_{0,i}$, where $C_{0,j}=C_0(\partial_{t^j})$ and $\partial_i$ denotes differentiation with respect to $t^i$.
A Frobenius-type structure in the sense of Hertling--Manin \cite[Definition 4.1]{HM} also has holomorphic endomorphisms $U,V$ satisfying
\begin{equation}\label{eq:grading}
    \begin{gathered}
        {}[C_0,U]=0,\qquad D_0 U-[C_0,V]+C_0=0,\\
        D_0 V=0,\qquad U^{*_{\eta_0}}=U,\qquad V^{*_{\eta_0}}=-V,
    \end{gathered}
\end{equation}
where $*_{\eta_0}$ denotes the bilinear adjoint.

\section{Holomorphic boundary and parallel sections}\label{sec:primitive}

\subsection{The boundary and the existence problem}

In this section we study the limiting behavior of the flat connection $\mathscr D_{\tau,\bar\tau}$ defined by \eqref{eq:CV-family}.
Our purpose is to obtain a family of flat holomorphic connections on $H_0$ whose dependence on $\tau$ is linear.
Throughout this section all connections are taken along $S$.

We first fix the identification of the bundles of states with $H_0$.
If the coefficients of $\mathscr D_{\tau,\bar\tau}$ are real analytic in $\tau$, then locally we can replace $\bar\tau$ by an independent complex variable $\sigma$.
In this way the original family is identified with the restriction of $\mathscr D_{\tau,\sigma}$ to the real slice $\{(\tau,\sigma):\sigma=\bar\tau,\ \tau\ne0\}$.
The problem is to continue this family to a sector meeting the real slice and to determine whether the coefficients have limits as $\sigma$ tends to zero for fixed $\tau\ne0$.
We refer to the resulting limit in the given identification as the holomorphic boundary.
In the case of an LG model we are thus keeping the holomorphic superpotential $\tau f_t$ fixed.
Only after obtaining the boundary connection do we let $\tau$ tend to zero.

It is natural to ask whether the semi-classical expansion of the $tt^*$ metric can be used to compute this limit.
On the real slice we have $r=|\tau|$, so that the continuation of $r$ is given by a branch of $(\tau\sigma)^{1/2}$.
For example, a term of the form $e^{-r^2}$ does not contribute to any coefficient of the asymptotic expansion in powers of $r^{-1}$ as $r\to\infty$.
Its continuation $e^{-\tau\sigma}$, however, takes the value $1$ at $\sigma=0$.
Thus we need a separate estimate near $r=0$.

\subsection{A boundary criterion and flat coordinates}

Write $D_{\tau,\sigma}$ for the continued Chern connection and $B_{\tau,\sigma}$ for the continuation of the adjoint Higgs field $C_0^{\dagger_{g_\tau}}$.
To obtain the desired limit, it suffices to study the Chern connection $D_{\tau,\sigma}$ and the term $\sigma B_{\tau,\sigma}$ separately.
This is particularly useful when the Hermitian metric itself becomes singular as the scale tends to zero.

\begin{thm}[Boundary and parallel transport]\label{thm:boundary}
    Let $H_0\to S$ be a holomorphic bundle on a simply connected coordinate domain, $C_0$ a holomorphic endomorphism-valued one-form and $D_0$ a holomorphic connection.
    For each small $\tau\ne0$ let
    $\mathscr D_{\tau,\sigma}=D_{\tau,\sigma}+\tau C_0+\sigma B_{\tau,\sigma}$
    be flat along $S$ in a sector approaching $\sigma=0$.
    Assume for fixed $\tau$ that
    \begin{equation*}
        D_{\tau,\sigma}\longrightarrow D_0,\qquad
        \sigma B_{\tau,\sigma}\longrightarrow0
        \quad\text{in }C^1_{\rm loc}(S).
    \end{equation*}
    Then $\nabla_\tau^+=D_0+\tau C_0$ is flat for every $\tau\in\mathbb C$.
    If $D_{\tau,\sigma}$ preserves a fixed holomorphic bilinear pairing $\eta_0$, so does $D_0$.

    Fix $t_0\in S$ and $a\in H_{0,t_0}$.
    The $\mathscr D_{\tau,\sigma}$-parallel section $\zeta_{\tau,\sigma}$ with that initial value converges locally uniformly to the $\nabla_\tau^+$-parallel section $\zeta_\tau$ with the same value.
    The latter is entire in $\tau$ and holomorphic on $S$.
    Writing $\zeta_\tau=\sum_{j\ge0}\tau^j\zeta^{[j]}$ and $\zeta_0=\zeta^{[0]}$, we have
    \begin{equation*}
        D_0\zeta_0=0,\qquad D_0\zeta^{[j]}=-C_0\zeta^{[j-1]}\quad(j\ge1).
    \end{equation*}
\end{thm}

\begin{proof}
    Fix a sufficiently small $\tau\ne0$.
    Since the curvature depends continuously on the coefficients of a connection and their first derivatives, letting $\sigma$ tend to zero in the flatness equation gives
    \begin{equation*}
        0=F_{D_0}+\tau d_{D_0}C_0+\tau^2 C_0\wedge C_0.
    \end{equation*}
    The right hand side is a polynomial in $\tau$ which vanishes for every sufficiently small nonzero $\tau$.
    Hence all its coefficients vanish, and $\nabla_\tau^+$ is flat for all $\tau\in\mathbb C$.
    Similarly, passing to the limit in the equation $D_{\tau,\sigma}\eta_0=0$ gives $D_0\eta_0=0$ whenever the former equation holds.

    We next consider the parallel transport of $a$ from $t_0$ to a point $t\in S$.
    By the flatness of the connections and the simple connectivity of $S$, the parallel transport is independent of the choice of the path.
    Along a fixed path, the assertion follows from the continuous dependence of the solution of a linear ordinary differential equation on its coefficients.
    To see that the convergence is locally uniform, we join $t_0$ to the center of a coordinate ball by a fixed path and then join the center to a variable point of a smaller ball by a radial segment.
    The integral equation for parallel transport gives uniform convergence on the smaller ball.
    Covering a compact subset of $S$ by finitely many such balls, we obtain the desired convergence.
    In particular, we have
    \begin{equation}\label{eq:double-limit}
        \zeta_\tau=\lim_{\sigma\to0}\zeta_{\tau,\sigma},\qquad
        \nabla_\tau^+\zeta_\tau=0,\qquad \zeta_\tau(t_0)=a.
    \end{equation}
    Since the $(0,1)$-part of $\nabla_\tau^+$ is the Dolbeault operator of $H_0$, the section $\zeta_\tau$ is holomorphic on $S$.
    Moreover, along a fixed path the $j$th iterated integral in the expansion of the parallel transport is bounded in norm by $K^j(1+|\tau|)^j/j!$, where $K$ depends only on the path and the connection coefficients along it.
    It follows that $\zeta_\tau$ is entire in $\tau$.
    Substituting its Taylor expansion into \eqref{eq:double-limit} and comparing the coefficients of $\tau^j$, we obtain the recurrence relations with $\zeta^{[j]}(t_0)=0$ for $j\ge1$.
\end{proof}

On the real slice, parallelism gives
\begin{equation*}
    D_\tau^{0,1}\zeta_{\tau,\bar\tau}
    =-\bar\tau C_0^{\dagger_{g_\tau}}\zeta_{\tau,\bar\tau}.
\end{equation*}
Under the hypotheses of Theorem~\ref{thm:boundary}, taking the boundary first removes this obstruction while retaining $\tau C_0$.
The second limit gives the parallel extension of the chosen initial state.
In particular,
\begin{equation*}
    \zeta_0=\lim_{\tau\to0}\lim_{\sigma\to0}\zeta_{\tau,\sigma},
    \qquad
    (D_0)_X\zeta^{[1]}=-\lim_{\tau\to0}\tau^{-1}(\tau C_{0,X})\zeta_0.
\end{equation*}
Thus the first two coefficients of $\zeta_\tau$ play different roles.
The constant term $\zeta_0$ is the $D_0$-parallel extension of the initial state, while the differential of $\zeta^{[1]}$ in a $D_0$-parallel frame is the map $X\mapsto-C_{0,X}\zeta_0$.
If this map is an isomorphism, the components of $\zeta^{[1]}$ form a system of local coordinates on $S$.
In the next section we shall see that these coordinates are flat for the induced Frobenius metric.

Notice that the above expansion is taken with respect to $\tau$ after passing to the boundary.
The existence of the boundary alone does not imply an expansion in integral powers of $\sigma$.
If $\mathscr D_{\tau,\sigma}=\nabla_\tau^++\sum_{j\ge1}\sigma^j L_{\tau,j}$, where $L_{\tau,j}$ are endomorphism-valued one-forms along $S$, then its curvature coefficient of degree $k\ge1$ is
\begin{equation*}
    d_{\nabla_\tau^+}L_{\tau,k}+
    \sum_{\substack{i+j=k\\i,j\ge1}}L_{\tau,i}\wedge L_{\tau,j}.
\end{equation*}
Write $\zeta_{\tau,\sigma}=\sum_{j\ge0}\sigma^j\zeta_\tau^{\langle j\rangle}$ in this expansion, with $\zeta_\tau^{\langle 0\rangle}=\zeta_\tau$.
The first coefficient satisfies $\nabla_\tau^+\zeta_\tau^{\langle 1\rangle}=-L_{\tau,1}\zeta_\tau$ and $\zeta_\tau^{\langle 1\rangle}(t_0)=0$.
It is obtained by integrating the transported right-hand side along a path.

\begin{ex}[Dependence on the identification]
    Take the trivial flat line on a disk with $C_0=0$ and constant unit metric.
    The scale-dependent holomorphic frame $\exp(t/|\tau|^2)$ changes $d$ into $d+dt/(\tau\sigma)$ after complexification.
    Thus the same family has a regular boundary in one identification and a pole in another.
    We fix the identification before asking about convergence.
\end{ex}

\section{Pullback by a primitive section}\label{sec:frobenius}

In the preceding section we obtained a flat holomorphic connection $D_0$ on the bundle of states and a $D_0$-parallel section $\zeta_0$ by taking two successive limits.
We now explain how to construct a Frobenius manifold on the parameter space $S$ from these data.

Let $H_0\to S$ be a holomorphic vector bundle endowed with a flat holomorphic connection $D_0$ and a holomorphic endomorphism-valued one-form $C_0$.
For any $D_0$-parallel section $\zeta_0$ of $H_0$, define the infinitesimal period map by
\begin{equation}\label{eq:period-map}
    \mathbb I:T^{1,0}S\longrightarrow H_0,\qquad
    \mathbb I(X)=-C_{0,X}\zeta_0.
\end{equation}
We call $\zeta_0$ primitive if $\mathbb I$ is an isomorphism.
We then write $\mathcal I=\mathbb I^{-1}:H_0\to T^{1,0}S$ for the pullback map.
Thus $\mathcal I(a)$ is the unique direction $X$ for which $-C_{0,X}\zeta_0=a$.
Composing the Higgs action on states then defines a multiplication of parameter directions, and the vector corresponding to $\zeta_0$ is its unit.

Let us first examine the primitivity condition in the case of an LG model.
Writing $\zeta_0=[a\Omega]$, we see from \eqref{eq:milnor-action} that $\mathbb I$ is the composition of the Kodaira--Spencer map with multiplication by $-[a]$ in the Milnor ring, followed by the identification of the ring with $H_{0,t}$ via $\Omega$.
Suppose that the Kodaira--Spencer map is an isomorphism.
Then $\zeta_0$ is primitive if and only if $[a]$ is a unit in the Milnor ring.
Indeed, if multiplication by $[a]$ is invertible, its inverse applied to $1$ gives the multiplicative inverse of $[a]$.
In particular, on the Morse locus this condition means that $a$ is nonzero at each critical point.
Since invertibility is an open condition, it suffices to choose such a unit at the initial point and then restrict the parallel section to a sufficiently small neighborhood.

We first use the symmetric bilinear pairing $\eta_0$ to construct the Frobenius metric.
The relation between this metric and the Hermitian metric of the $tt^*$ bundle will be discussed at the end of this section.

\subsection{The multiplication and the flat pencil}

\begin{thm}\label{thm:frobenius}
    Let $H_0\to S$ be a holomorphic vector bundle over a complex manifold $S$, with holomorphic connection $D_0$, holomorphic endomorphism-valued one-form $C_0$, and nondegenerate symmetric holomorphic bilinear pairing $\eta_0$.
    Let $X,Y$ denote tangent vectors and $a,b$ fiber vectors.
    Write $C_{0,X}=C_0(X)$ and let $d_{D_0}$ be the exterior covariant derivative.
    For a holomorphic section $\zeta_0$ of $H_0$, define $\mathbb I:T^{1,0}S\to H_0$ by $\mathbb I(X)=-C_{0,X}\zeta_0$.
    When $\mathbb I$ is invertible, define $\circ$, $e$, $\nabla^{\rm F}$, and $g^{\rm F}$ on $T^{1,0}S$ by
    \begin{align*}
        X\circ Y&=-\mathbb I^{-1}C_{0,X}\mathbb I(Y),&
        e&=\mathbb I^{-1}\zeta_0,\\
        \nabla^{\rm F}&=\mathbb I^{-1}D_0\mathbb I,&
        g^{\rm F}(X,Y)&=\eta_0(\mathbb I(X),\mathbb I(Y)).
    \end{align*}
    Write $L_XY=X\circ Y$.

    Assume that $D_0$ is flat, $D_0\zeta_0=0$, $\mathbb I$ is an isomorphism, and
    \begin{equation*}
        \begin{gathered}
            d_{D_0}C_0=0,\qquad C_0\wedge C_0=0,\qquad D_0\eta_0=0,\\
            \eta_0(C_{0,X}a,b)=\eta_0(a,C_{0,X}b)
        \end{gathered}
    \end{equation*}
    for all $X,a,b$.
    \begin{enumerate}
        \item Let $\tau\in\mathbb C$ be a scalar parameter.
        The product is commutative and associative with unit $e$, and $\nabla^{\rm F}e=0$.
        The metric is multiplication invariant and its Levi--Civita connection is the flat connection $\nabla^{\rm F}$.
        In local flat coordinates, the multiplication tensor with its indices lowered by $g^{\rm F}$ is the third derivative of a holomorphic potential satisfying WDVV.
        For each $\tau$, the connections along $S$ satisfy
        \begin{equation}\label{eq:pullback-connection}
            \mathbb I^{-1}(D_0+\tau C_0)\mathbb I=\nabla^{\rm F}-\tau L.
        \end{equation}

        \item Let $U,V$ be holomorphic endomorphisms of $H_0$, let $q\in\mathbb C$, and put $E=\mathbb I^{-1}U\zeta_0$.
        Write $*_{\eta_0}$ for the bilinear adjoint.
        Assume in addition that $V\zeta_0=q\zeta_0$ and
        \begin{equation*}
            \begin{gathered}
                {}[C_0,U]=0,\qquad D_0U-[C_0,V]+C_0=0,\\
                D_0V=0,\qquad U^{*_{\eta_0}}=U,\qquad V^{*_{\eta_0}}=-V.
            \end{gathered}
        \end{equation*}
        Then $E$ is an Euler field of charge $2q$.
        Together with $E$, the data in Part~\textup{(1)} define a conformal Frobenius manifold.
    \end{enumerate}
\end{thm}

\begin{proof}
    We first make an observation which will be used several times in the proof.
    Since $\mathbb I$ is an isomorphism, every element of a fiber of $H_0$ can be written as $C_{0,Z}\zeta_0$ for some tangent vector $Z$.
    Consequently, an endomorphism commuting with all the $C_{0,Z}$ is uniquely determined by its value on $\zeta_0$.

    By the definition of the pullback, $\nabla^{\rm F}$ is flat and preserves $g^{\rm F}$.
    It remains to show that its torsion vanishes.
    Applying $\mathbb I$ to the torsion of $\nabla^{\rm F}$, we obtain
    \begin{equation*}
        D_{0,X}\mathbb I(Y)-D_{0,Y}\mathbb I(X)-\mathbb I([X,Y])
        =-(d_{D_0}C_0)(X,Y)\zeta_0=0,
    \end{equation*}
    where we used $D_0\zeta_0=0$.
    Thus $\nabla^{\rm F}$ is the Levi--Civita connection and admits local flat coordinates.

    \emph{Part~\textup{(1)}.}
    We have $\mathbb I(X\circ Y)=C_{0,X}C_{0,Y}\zeta_0$, which is symmetric in $X,Y$.
    The endomorphisms $C_{0,X\circ Y}$ and $-C_{0,X}C_{0,Y}$ commute with all $C_{0,Z}$ and agree on $\zeta_0$.
    They are therefore equal, which gives associativity.
    The definitions give $X\circ e=X$ and $\nabla^{\rm F}e=0$, and the symmetry of the Higgs operators for $\eta_0$ gives multiplication invariance.

    In flat coordinates $t^i$, write $s_i=\mathbb I(\partial_{t^i})$ for the $D_0$-parallel frame and $C_{0,i}=C_0(\partial_{t^i})$.
    The multiplication tensor with its indices lowered by $g^{\rm F}$ has components
    \begin{equation*}
        c_{ijk}=-\eta_0(C_{0,i}s_j,s_k),\qquad
        \partial_\ell c_{ijk}=-\eta_0((\partial_\ell C_{0,i})s_j,s_k).
    \end{equation*}
    By the commutativity of the multiplication and the invariance of $g^{\rm F}$, $c_{ijk}$ is symmetric in $i,j,k$.
    Since the sections $s_i$ are parallel, the equation $d_{D_0}C_0=0$ gives $\partial_\ell C_{0,i}=\partial_i C_{0,\ell}$ and hence $\partial_\ell c_{ijk}=\partial_i c_{\ell jk}$.
    Thus $\partial_\ell c_{ijk}$ is symmetric in all four indices.
    Applying the Poincar\'e lemma successively on a sufficiently small coordinate ball, we obtain a holomorphic function $\mathcal F$ such that $c_{ijk}=\partial_i\partial_j\partial_k\mathcal F$.
    In terms of $\mathcal F$, the associativity of the multiplication is precisely the WDVV equation.
    Equation~\eqref{eq:pullback-connection} follows from the definitions of $\nabla^{\rm F}$ and the product.

    \emph{Part~\textup{(2)}.}
    The operators $C_{0,E}$ and $-U$ commute with every $C_{0,X}$ and agree on $\zeta_0$, so $C_{0,E}=-U$.
    Applying the equation for $D_0U$ to $\zeta_0$ gives
    \begin{equation*}
        \mathbb I(\nabla^{\rm F}_X E)=(V+(1-q)I)\mathbb I(X).
    \end{equation*}
    Since $D_0V=0$, the field $E$ is affine in flat coordinates.
    Since $V^{*_{\eta_0}}=-V$, the formula gives $\mathcal L_E g^{\rm F}=(2-2q)g^{\rm F}$.

    Write $C^{\rm F}=-L$ for the pulled-back Higgs field and $U^{\rm F}=\mathbb I^{-1}U\mathbb I$ for the pulled-back endomorphism.
    Put $A(X)=\nabla^{\rm F}_XE$ and write $\nabla^{\rm End}$ for the endomorphism connection induced by $\nabla^{\rm F}$.
    For a flat vector field $X$, closedness of $C^{\rm F}$ and $C^{\rm F}_E=-U^{\rm F}$ give
    \begin{equation*}
        \nabla^{\rm End}_E C^{\rm F}_X
        =-\nabla^{\rm End}_X U^{\rm F}-C^{\rm F}_{A(X)} .
    \end{equation*}
    The Lie derivative on each vector argument is $\mathcal L_E=\nabla^{\rm F}_E-A$.
    Substituting the equation for $D_0U$ and the formula for $A$ yields
    \begin{equation*}
        (\mathcal L_E C^{\rm F})_X=-\nabla^{\rm End}_X U^{\rm F}-[A,C^{\rm F}_X]=C^{\rm F}_X .
    \end{equation*}
    This is $\mathcal L_E(\circ)=\circ$.
\end{proof}

Theorem~\ref{thm:frobenius} is the special case of the construction of Hertling and Manin \cite[Theorem~4.5]{HM} in which the infinitesimal period map is already an isomorphism.
We have included the proof to make explicit the sign convention for the multiplication and the dependence of the Euler field on the grading.
For Frobenius-type data satisfying \eqref{eq:grading}, the meromorphic structure connection of pairing weight zero on the pullback of $H_0$ to the product with the $\tau$-line is
\begin{equation*}
    D_0+\tau C_0+(V/\tau-U)d\tau.
\end{equation*}
The mixed curvature vanishes by \eqref{eq:grading}.
The pairing $\eta_0$ identifies the fiber at $\tau$ with the dual of the fiber at $-\tau$.
Equation~\eqref{eq:pullback-connection} concerns the restriction to the directions along $S$.
For a family $\zeta_\tau$ obtained by the parallel transport of Theorem~\ref{thm:boundary}, its pullback $\mathcal I\zeta_\tau$ is parallel for $\nabla^{\rm F}-\tau L$.
In a $D_0$-parallel frame, $d\zeta^{[1]}=\mathbb I$, so the coordinates supplied by Theorem~\ref{thm:boundary} are flat for $\nabla^{\rm F}$.

For the purely holomorphic data the same pullback formulas apply to formal power series at a base point with invertible constant period matrix.
Indeed the inverse exists by formal matrix inversion, and the successive primitives in the proof are obtained by integrating homogeneous terms.
This formal construction by itself gives no sectorial convergence.

\subsection{The Hermitian metric and the CDV conditions}

Suppose now that $H_0$ also carries a $tt^*$ structure.
By the same period map $\mathbb I$ we can pull back both the Hermitian metric and the real structure to the tangent bundle of $S$.
A natural question is whether the resulting $tt^*$ structure is compatible with the Frobenius structure constructed above in the sense of Hertling \cite{Her}.
Since the Chern connection of the Hermitian metric may differ from $D_0$, we express the compatibility conditions in terms of the difference of these two connections.

\begin{prop}[Hermitian enhancement]\label{prop:cdv}
    Assume the hypotheses of Theorem~\ref{thm:frobenius}, including Part~\textup{(2)}, with $q$ real.
    Suppose $H_0$ also carries a $tt^*$ structure $(h,D^h,C_0,\kappa)$ for the same holomorphic structure, with $h(a,\kappa b)=\eta_0(a,b)$.
    Put $e=\mathbb I^{-1}\zeta_0$, $E=\mathbb I^{-1}U\zeta_0$, $A=D^h-D_0$ and $Q=V+A_E$.
    Then the pulled-back Hermitian metric and real structure give a CDV structure in the sense of \cite[Definition 4.6]{Her} if and only if
    \begin{equation}\label{eq:cdv-test}
        A_e\zeta_0=0,\qquad
        Q^{\dagger_h}=Q,\qquad
        D^{h,1,0}Q+[C_0,\kappa U\kappa]=0.
    \end{equation}
\end{prop}

\begin{proof}
    Pullback transports the harmonic bundle equations and identifies $C_0$ with $-L$ and $U$ with $L_E$.
    Let $D^{h,{\rm F}}=\mathbb I^{-1}D^h\mathbb I$.
    The unit condition $D^{h,{\rm F}}_e e=0$ is precisely $A_e\zeta_0=0$.
    Since $\nabla^{\rm F}$ is torsion free, the Euler calculation in Theorem~\ref{thm:frobenius} gives
    \begin{equation*}
        D^{h,{\rm F}}_E-\mathcal L_E-(1-q)I
        =\mathbb I^{-1}(V+A_E)\mathbb I .
    \end{equation*}
    This fixes the only possible CDV grading.
    Both connections preserve $\eta_0$, so $Q$ is skew for $\eta_0$.
    Hermitian self-adjointness then gives $\kappa Q\kappa=-Q$.
    Symmetry of $U$ for $\eta_0$ gives $U^{\dagger_h}=\kappa U\kappa$.
    The equation $d_{D^h}C_0=d_{D_0}C_0=0$ implies $[A_X,C_{0,E}]=[A_E,C_{0,X}]$.
    Using $U=-C_{0,E}$ we obtain
    \begin{equation*}
        D^{h,1,0}U-[C_0,Q]+C_0=D_0U-[C_0,V]+C_0=0.
    \end{equation*}
    The remaining differential equation for a CV structure is the last equation in \eqref{eq:cdv-test}.
    Conversely these tests are required by the CV equations and the unit and Euler conditions of \cite[Definition 2.16, Theorem 4.5 and Definition 4.6]{Her}.
\end{proof}

This criterion can use the normalized real-slice data at a fixed scale, for instance at $\tau=1$ if the pairing has been matched.
Passing to a leading Hermitian coefficient in a singular limit separately requires the harmonic bundle equations for that coefficient.
In particular, the factor $|\tau|^2$ in the curvature equation can preserve contributions from lower terms of a large-scale expansion.

\section{Landau--Ginzburg models and primitive forms}\label{sec:LG}

In this section we apply the preceding construction to the deformation of an LG model.
Suppose that a primitive form is given for a universal unfolding.
We first determine the section of the Jacobi bundle which gives rise to the same Frobenius structure.
We then study the existence of the holomorphic boundary and the parallelism of this section for weighted homogeneous singularities.

In order to study the dependence of the harmonic metric on $\tau$, we shall make a change of variables according to the weights of the superpotential.
In general such a change of variables does not preserve the K\"ahler metric on $M$.
For this reason we shall also study how the inner product of two cohomology classes depends on the choice of the K\"ahler metric.

\subsection{The comparison problem}

Consider the deformation $F:M\times S\to\mathbb C$ introduced in Section~\ref{sec:prelim}.
The action of $C_0$ on the Jacobi bundle $H_0$ is well defined by \eqref{eq:milnor-action} even when several critical points coalesce.
For a section $[a\Omega]$ of $H_0$, the infinitesimal period map is given by $X\mapsto-[(Xf_t)a\Omega]$.
In particular, if we restrict the deformation to a submanifold of dimension less than $\mu$, this map cannot be surjective.
Thus even when a flat boundary pencil exists on such a submanifold, there is no primitive section for the full Jacobi bundle.

Let us recall the construction of a primitive form for a universal unfolding of an isolated hypersurface singularity.
Denote by $\Omega^\bullet_{/S}$ the relative holomorphic differential forms near the critical locus and by $d_z$ the differential in the fiber directions.
Introducing a formal variable $b$ independent of $\tau$, we consider the complex $(\Omega^\bullet_{/S}[[b]],df_t\wedge+b\,d_z)$.
Its top cohomology gives the completed Brieskorn lattice $\mathcal H_F^{(0)}$ locally over $S$.
By setting $b=0$, we obtain the reduction map $r^{(0)}:\mathcal H_F^{(0)}\to H_0$.

A primitive form $\zeta^{(0)}$ is a section of this lattice satisfying the primitivity condition as well as conditions on the Gauss--Manin derivatives, the higher residue pairing and the grading \cite[Definition~3.21]{LLS}.
The reduction of $b\nabla_X^{\rm GM}\zeta^{(0)}$ is $C_{0,X}r^{(0)}(\zeta^{(0)})$ in the displayed sign convention.
For $s=r^{(0)}(\zeta^{(0)})$, our period map $\mathbb I(X)=-C_{0,X}s$ has the opposite sign.
Consequently we compare with the usual singularity-theoretic product and unit after negating both, keeping the metric and Euler field fixed.

\begin{prop}[Comparison by a single section]\label{prop:comparison}
    Let $F$ be a universal unfolding with a primitive form $\zeta^{(0)}$ and put $s=r^{(0)}(\zeta^{(0)})$.
    Suppose a boundary pencil $D_0+\tau C_0$ on $H_0$ is flat for all $\tau$, with the action \eqref{eq:milnor-action} and $D_0$-parallel residue pairing \eqref{eq:residue}.
    Then the reduction $s$ is obtained by parallel transport of its value at a base point if and only if $D_0s=0$.
    In that case the pullback gives the primitive-form multiplication, unit, metric and Levi--Civita connection with the signs specified above.
    For the singularity-theoretic Euler field $E$ and charge $2q$, the grading data are
    \begin{equation*}
        U=-m_{[f_t]},\qquad
        V=\mathbb I\bigl(\nabla^{\rm F}E-(1-q)I\bigr)\mathbb I^{-1},
        \qquad \mathbb I(X)=-C_{0,X}s .
    \end{equation*}
\end{prop}

\begin{proof}
    The first assertion follows from the uniqueness of parallel transport.
    Suppose now that $D_0s=0$.
    By the primitivity of $\zeta^{(0)}$, the map $\mathbb I$ is an isomorphism.
    The two constructions use the same multiplication in the Milnor ring, with opposite signs for the period maps.
    Consequently the multiplication and the unit both change sign, whereas the two signs cancel when we evaluate the residue pairing on the images of two tangent vectors.
    Thus the two metrics coincide, and the equality of their connections follows from the uniqueness of the Levi--Civita connection.
    For the Euler field, $[Ef_t]=[f_t]$, so $\mathbb I^{-1}U\mathbb I=L_E$.
    Write $B(X)=\nabla_X^{\rm F}E$.
    Affineness of $E$ and $\mathcal L_E g^{\rm F}=(2-2q)g^{\rm F}$ give parallelism and skew symmetry of $B-(1-q)I$.
    Since $[E,e]=-e$ and the unit is parallel, $B(e)=e$ and $Vs=qs$.
    Potentiality gives $(\nabla_X^{\rm F}L)_E=(\nabla_E^{\rm F}L)_X$.
    Expanding $\mathcal L_E(\circ)=\circ$ therefore gives
    \begin{equation*}
        \nabla_X^{\rm End}(L_E)=(\nabla_E^{\rm F}L)_X+L_{BX}
        =L_X+[B,L_X].
    \end{equation*}
    Transporting this identity and $[L_X,L_E]=0$ to $H_0$ proves the remaining equations in \eqref{eq:grading}.
\end{proof}

\subsection{Changing the K\"ahler metric}\label{subsec:metric}

We shall use two changes of the K\"ahler metric in this paper.
In the study of weighted homogeneous singularities, the dilation of the variables changes the metric by different factors in different coordinate directions.
In the semi-classical analysis of Section~\ref{sec:holim}, we shall choose a metric which is constant in a system of Morse coordinates near each critical point.
In both cases the harmonic representative of a given class may change.
The following lemma gives a sufficient condition for the inner product of two such classes to remain unchanged.

Fix a holomorphic function $f$ on a complete K\"ahler manifold $M$ of complex dimension $n$.
Write $\delta_\tau=\bar\partial+\tau\,df\wedge$ and $\Delta_\tau$ for its Laplacian, with $\tau\ne0$.
Take the maximal closed extension on $L^2$ forms.
In each degree the reduced cohomology is $Z/B$, where $Z=\ker\delta_\tau$ and $B$ is the closure of the image from the preceding degree.
The unique representative in $Z\cap B^\perp$ is harmonic.
Uniformly equivalent metrics give the same $Z$ and $B$, since they give equivalent norms in every degree.

\begin{metriclemma}[Middle-degree inner product]
    Let $g_0,g_1$ be uniformly equivalent complete K\"ahler metrics on a complex $n$-fold $M$ and put $g_s=(1-s)g_0+sg_1$ for $0\le s\le1$.
    Let $L_s$ be exterior multiplication by the K\"ahler form $\omega_s$ of $g_s$.
    Fix a holomorphic $f$ and $\tau\ne0$, and let $\delta_\tau=\bar\partial+\tau\,df\wedge$.
    Suppose $L_su=0$ for every $g_s$-harmonic form $u$ of degree $n$ for $\delta_\tau$, at every $s$.
    Then the harmonic inner product on the reduced $L^2$ cohomology in degree $n$ is independent of $s$.
\end{metriclemma}

\begin{proof}
    We first show that the harmonic representatives of fixed cohomology classes depend differentiably on $s$.
    With respect to the $L^2$ inner product of $g_0$, write the inner product of $g_s$ in terms of a bounded positive invertible operator $A_s$.
    By the uniform equivalence of the metrics, the relative metric and its inverse are uniformly bounded.
    It follows from the formulas for the inverse matrix and the volume density that $A_s$ is differentiable in the operator norm.
    For the inclusion $i:B\hookrightarrow L^2$ in degree $n$, the $g_s$-orthogonal projection onto $B$ is
    \begin{equation*}
        P_s=i(i^*A_s i)^{-1}i^*A_s .
    \end{equation*}
    Indeed $i^*A_s i$ is bounded below, and $i^*A_s(1-P_s)=0$.
    Let $u_s$ and $v_s$ be the harmonic representatives of two fixed classes, obtained by applying $1-P_s$ to any two fixed closed representatives.
    Since $\dot u_s$ and $\dot v_s$ belong to $B$, they are orthogonal to all the harmonic forms with respect to $g_s$.
    Hence, when we differentiate the inner product, the only contribution comes from the variation of the Hodge star,
    \begin{equation*}
        \frac{d}{ds}\langle u_s,v_s\rangle_{g_s}
        =\int_M u_s\wedge\dot{*}_{s}\,\overline{v_s}.
    \end{equation*}

    In degree $n$ let $J$ act by $(-1)^q$ on forms of type $(p,q)$ and put $\epsilon_n=(-1)^{n(n-1)/2}(-i)^n$.
    The Hodge star formula on the Lefschetz primitive subspace $\ker L_s$ is $*_s=\epsilon_n J$.
    Since $\overline{v_s}$ lies in this subspace, differentiation gives
    \begin{equation*}
        \dot{*}_{s}\,\overline{v_s}
        =(\epsilon_n J-*_s)\frac{d}{ds}\overline{v_s}.
    \end{equation*}
    Both operators in parentheses preserve the orthogonal complement $L_s\Lambda^{n-2}$ of $\ker L_s$ and agree on $\ker L_s$.
    The right side is therefore divisible by $\omega_s$.
    Its wedge product with $u_s$ vanishes because $L_su_s=0$.
\end{proof}

We explain two ways to check the hypothesis of the lemma.
Write $Q=\delta_\tau$ and $\bar Q=\partial+\bar\tau\,d\bar f\wedge$.
For $\Lambda_s=L_s^\dagger$ the K\"ahler identities are
\begin{equation*}
    [\Lambda_s,\bar Q]=iQ^\dagger,\qquad
    [\Lambda_s,Q]=-i\bar Q^\dagger .
\end{equation*}
The added wedge terms satisfy these identities by the wedge and contraction relations in a unitary frame.
Commuting $\Lambda_s$ with $Q\bar Q+\bar Q Q=0$ gives equality of the two Laplacians.
These identities on compactly supported forms suffice for equality of the closed quadratic forms.
Indeed completeness gives cutoffs tending to one with gradients tending uniformly to zero.
The potential commutes with the cutoffs, and local smoothing after cutoff gives a common core for the form norms.

If $u$ is harmonic for $Q$, it is also harmonic for $\bar Q$.
Thus $L_su$ is harmonic by $[Q,L_s]=0$ and the adjoint commutator identity.
Here $L_s$ is bounded and the identities hold distributionally.
It follows that $L_su=0$ whenever reduced cohomology in degree $n+2$ vanishes.
Vanishing for one of the equivalent metrics suffices.

For constant K\"ahler metrics on $\mathbb C^n$, choose a $(1,0)$-form $\lambda$ with linear coefficients and $\bar\partial\lambda=\omega_s$.
Let $\chi_R$ be one on the ball of radius $R$, vanish outside the ball of radius $2R$ and satisfy $|d\chi_R|\le C/R$.
Then
\begin{equation*}
    Q(\chi_R\lambda\wedge u)
    =\chi_R L_su+\bar\partial\chi_R\wedge\lambda\wedge u
    \longrightarrow L_su\quad\text{in }L^2 .
\end{equation*}
The error is bounded by a constant times the $L^2$ norm of $u$ on the annulus.
Hence $L_su$ is both harmonic and in the closure of the image, so it vanishes.

\subsection{Evaluation of a reduced class}\label{subsec:eval}

We next explain how to identify a reduced cohomology class by its values at the Morse critical points.
Fix $\tau\ne0$ and write $\delta_\tau=\bar\partial+\tau\,df\wedge$ as in Section~\ref{subsec:metric}.
Let $u$ be a smooth $\delta_\tau$-closed $L^2$ form of degree $n$.
In volume coordinates $\Omega=dz_1\wedge\cdots\wedge dz_n$, denote by $a_k(u)$ the coefficient of $\Omega$ in the $(n,0)$-component of $u$ at $p_k$.

Since point evaluation is not continuous in the $L^2$ norm, it is necessary to show that $a_k(u)$ is unchanged when we add a smooth form in the closure of the image of $\delta_\tau$.
For this purpose we shall express $a_k(u)$ as an integral of $u$ against a compactly supported form which is closed with respect to the opposite twist $\delta_{-\tau}$.

For the local construction take any holomorphic coordinates $z$ and put $w_j=\partial_{z_j}f$.
The Jacobian of $z\mapsto w$ is the Hessian of $f$, so the $w_j$ form a coordinate system near $p_k$.
In a small coordinate polydisk choose radial cutoffs $\chi_j=\chi_j(w_j)$ that are one near zero and vanish outside a compact subset.
For a local holomorphic function $A$ and a scale $\tau\ne0$, put
\begin{equation}\label{eq:compact-representative}
    q_{\tau,j}=\chi_j dz_j+\frac{\bar\partial\chi_j}{\tau w_j},
    \qquad
    \Gamma_{\tau,k,A}=A\,q_{\tau,1}\wedge\cdots\wedge q_{\tau,n}.
\end{equation}
Each factor satisfies $\bar\partial q_{\tau,j}+\tau w_j dz_j\wedge q_{\tau,j}=0$.
Since $df=\sum_jw_jdz_j$, the product is $\delta_\tau$-closed and can be extended by zero.
In volume coordinates it equals $A\Omega$ near $p_k$ and vanishes near the other points.
In other coordinates one includes the coefficient of $\Omega$ in $A$.

With $h_k$ the Hessian determinant in volume coordinates, we claim that
\begin{equation}\label{eq:reduced-eval}
    \int_M u\wedge\Gamma_{-\tau,k,1}
    =c_n\tau^{-n}\frac{a_k(u)}{h_k},
    \qquad c_n=(-1)^{n(n-1)/2}(-2\pi i)^n .
\end{equation}
The wedge integral pairs the two reduced complexes because
\begin{equation*}
    \int_M\delta_\tau v\wedge w
    +(-1)^{\deg v}\int_M v\wedge\delta_{-\tau}w=0
\end{equation*}
for complementary degrees $\deg v+\deg w=2n-1$.
Integration by parts proves this on compact supports, and graph norm density extends it to the closed domains.

Locally, eliminate the components of $u$ in descending antiholomorphic degree.
The component of highest positive antiholomorphic degree is $\bar\partial$-closed.
Subtracting the twisted differential of a local Dolbeault primitive eliminates it and changes only lower degrees.
This leaves a holomorphic $A\Omega$ with $A(p_k)=a_k(u)$, since $df(p_k)=0$.
We may shrink the support of $\Gamma_{-\tau,k,1}$ into this neighborhood.
Indeed changing one cutoff changes its factor by the twisted differential for that factor of the cutoff difference divided by $-\tau w_j$.
The other factors are closed for their respective summands, so the product changes by a compactly supported exact form.

Replace $u$ first by $A\Omega$ and then by $\Gamma_{\tau,k,A}$ in the integral.
The second replacement uses the local primitive $(\chi_j-1)/(\tau w_j)$ of $q_{\tau,j}-dz_j$ for each factor.
The first form now has compact support, so the same argument replaces $\Gamma_{-\tau,k,1}$ by $\Omega$.
Only the $(0,n)$ component of $\Gamma_{\tau,k,A}$ contributes.
For a holomorphic function $b$ on the coordinate disk, Stokes' theorem gives
\begin{equation*}
    \int_{\mathbb C}\frac{\bar\partial\chi_j}{w_j}\wedge b(w_j)\,dw_j=-2\pi i\,b(0).
\end{equation*}
Interleaving the $dw_j$ with the cutoff derivatives gives the sign $(-1)^{n(n-1)/2}$.
Applying the disk formula successively and using $\det(\partial z/\partial w)(0)=h_k^{-1}$ proves \eqref{eq:reduced-eval}.

It follows from \eqref{eq:reduced-eval} that $a_k(u)$ depends only on the reduced cohomology class of $u$.
In particular, $a_k(\Pi_\tau u)=a_k(u)$ for the harmonic projection $\Pi_\tau$, even if the image of $\delta_\tau$ is not closed.
Whenever evaluation identifies the harmonic space with $\mathbb C^\mu$, the classes of $\Gamma_{\tau,k,1}$ give precisely the evaluation frame introduced in Section~\ref{sec:prelim}.
We can therefore apply the lemma of Section~\ref{subsec:metric} to compare the Gram matrices in this frame.

\subsection{Weighted deformations}

We now consider the universal unfolding of a weighted homogeneous polynomial of degree one.
Let $w_j>0$ be the weight of the variable $z_j$.
If $\phi_a$ is a homogeneous element of the Milnor basis of weight $d_a$, then the parameter $t^a$ in the term $t^a\phi_a$ has weight $\rho_a=1-d_a$.
The assumption $\rho_a>0$ for all $a$ allows us to relate the behavior of the metric at small scales to its behavior near the central polynomial at a fixed scale.

\begin{thm}[Existence of the holomorphic boundary]\label{thm:weighted-boundary}
    Let $f_*$ be a weighted-homogeneous polynomial of weight one on Euclidean $\mathbb C^n$ with an isolated critical point at the origin.
    Let $\phi_i$ be homogeneous polynomial representatives of a basis of its Jacobi algebra, with weights $d_i<1$.
    On a parameter neighborhood $S$ of the origin put $f_t=f_*+\sum_i t^i\phi_i$, and let $H_0\to S$ be the Jacobi bundle in the volume frame $\Omega=dz_1\wedge\cdots\wedge dz_n$.
    Write $C_{0,X}$ for multiplication by $[Xf_t]$ and $\eta_0$ for the Grothendieck residue pairing in this frame.
    Order and normalize the basis so that $\phi_1=1$, and write $\mathbf1=[\Omega]$.
    For $\tau\ne0$ use the harmonic metric $g_\tau$ in the holomorphic Jacobi identification of Section~\ref{sec:prelim} and its Chern connection $D_\tau$.
    Put $\mathscr D_{\tau,\bar\tau}=D_\tau+\tau C_0+\bar\tau C_0^{\dagger_{g_\tau}}$.

    Assume the Jacobi bundle has constant rank and the middle-degree harmonic comparison holds for all sufficiently small nonzero scales on the real slice.
    Assume the harmonic metrics are smooth along $S$ and $\mathscr D_{\tau,\bar\tau}$ is flat along $S$ and real analytic in the scale.
    After shrinking $S$ the connection continues in the scale variables to a domain
    \begin{equation*}
        0<|\tau|<\epsilon,\qquad 0<|\tau\sigma|<\delta,\qquad
        |\arg(\tau\sigma)|<\theta
    \end{equation*}
    for some $\epsilon,\delta>0$ and $0<\theta<\pi$.
    For each fixed $\tau$ in this punctured disk the continuation satisfies
    \begin{equation*}
        \mathscr D_{\tau,\sigma}\longrightarrow D_0+\tau C_0
        \quad\text{in }C^1_{\rm loc}(S)\quad\text{as }\sigma\to0.
    \end{equation*}
    The connection $D_0$ is holomorphic, flat and independent of $\tau$.
    It satisfies $D_0\eta_0=0$ and $D_0\mathbf1=0$, and $C_0$ is symmetric for $\eta_0$.
\end{thm}

\begin{proof}
    Write $w_j$ for the weights of the variables and put $\rho_a=1-d_a$.
    The main idea of the proof is to express the harmonic metric at scale $r$ in terms of the metric at a fixed small scale $r_*$ by means of a weighted dilation.
    For this purpose, we first construct a common holomorphic frame and prove that the residue pairing is parallel at each nonzero scale under consideration.
    We then establish the real analyticity of the metric at $r_*$ and derive its transformation laws under dilation and rotation.
    The power series argument by which we obtain the holomorphic limit from these two transformation laws is given in Theorem~\ref{thm:weighted} below.

    \medskip
    \noindent\emph{The polynomial frame and the Morse locus.}
    Write $z=R^w y$, that is, $z_j=R^{w_j}y_j$ with $\sum_j|y_j|^2=1$.
    Then
    \begin{equation*}
        R^{w_j-1}\partial_j f_t(R^w y)
        =\partial_j f_*(y)+\sum_a t^a R^{-\rho_a}\partial_j\phi_a(y).
    \end{equation*}
    The vector formed by the first terms on the right hand side does not vanish on the unit sphere.
    Otherwise weighted dilation would give critical points of $f_*$ arbitrarily close to the origin.
    The remaining terms tend uniformly to zero as $R\to\infty$ for bounded $t$, since all the $\rho_a$ are positive.
    It follows that no critical point can escape to infinity.
    After shrinking $S$, all the critical points therefore lie in a small neighborhood of the origin and the critical scheme is finite over $S$.
    By the constant rank assumption and Nakayama's lemma, the classes $s_i=[\phi_i\Omega]$ form a holomorphic frame of $H_0$.
    In particular, the Kodaira--Spencer map is an isomorphism.

    At a critical point $p$ the covectors $d\phi_a(p)$ span the cotangent space modulo the image of the Hessian.
    Indeed, express any linear function modulo the local Jacobian ideal as a linear combination of the $\phi_a$ and differentiate at $p$.
    The derivative of the difference is a linear combination of the differentials of $\partial_j f_t$.
    Thus $(z,t)\mapsto(\partial_j f_t(z))_j$ is a submersion along its zero set.
    The critical scheme is smooth, and its projection to $S$ is regular precisely where the Hessian is invertible.
    Properness and Sard's theorem give a dense open set of Morse parameters.

    \medskip
    \noindent\emph{Parallelism of the residue pairing.}
    Fix a small $\tau\ne0$.
    On the Morse locus, conjugation of harmonic forms is an antilinear involution by the K\"ahler identities in Section~\ref{subsec:metric}.
    Write $\kappa_\tau(v)=K\bar v$ in the polynomial frame and let $G_\tau$ be the harmonic Gram matrix.
    The bilinear pairing $g_\tau(u,\kappa_\tau v)$ has matrix
    \begin{equation*}
        E_\tau=(-1)^n(2\pi)^n\tau^{-n}\eta_0
    \end{equation*}
    by Theorem~\ref{thm:eta-exact} below.
    Its proof uses the opposite-twist comparison of Section~\ref{subsec:eval} and is independent of the large-scale estimates.
    Both twists satisfy the assumed comparison.
    In matrix notation $G_\tau=E_\tau K$ and $K\bar K=I$, whence
    \begin{equation*}
        G_\tau\bar E_\tau^{-1}G_\tau^T=E_\tau .
    \end{equation*}
    The total residue pairing is holomorphic through collisions.
    Indeed the sum of the local residues is computed on a fixed small residue cycle around the central zero by deforming the cycle for small $t$.
    The denominators stay nonzero there, so the integral is holomorphic in $t$.
    Nondegeneracy and continuity therefore extend the matrix identity to all of $S$.
    Applying $\partial$ and using $\partial\bar E_\tau=0$ gives
    \begin{equation*}
        \partial E_\tau=(\partial G_\tau G_\tau^{-1})E_\tau
        +E_\tau(\partial G_\tau G_\tau^{-1})^T .
    \end{equation*}
    This is $D_\tau\eta_0=0$ in the column convention of Section~\ref{sec:prelim}.

    \medskip
    \noindent\emph{Analyticity at a fixed scale.}
    Choose $r_*>0$ small enough for the hypotheses to hold and put $G=G_{r_*}$.
    Let $C_a$ be multiplication by $[\phi_a]$ and put $\Theta_a=(\partial_a G\,G^{-1})^T$.
    Holomorphicity of $C_b$ gives $D_{r_*}^{1,0}C_b^\dagger=0$ for the induced connection on endomorphisms.
    The mixed component of flatness therefore reads
    \begin{equation*}
        \partial_{\bar b}\Theta_a
        =r_*^2[C_a,(G^T)^{-1}\bar C_b^T G^T].
    \end{equation*}
    Differentiate $\partial_a G=\Theta_a^T G$ in $\bar t^a$ and sum over $a$.
    With $\Delta_{\mathbb R}$ the sum of real second derivatives on the base, we obtain
    \begin{equation*}
        \tfrac14\Delta_{\mathbb R}G
        =\sum_a\left(r_*^2[C_a,C_a^\dagger]^T G
        +(\partial_a G)G^{-1}\partial_{\bar a}G\right).
    \end{equation*}
    The right side is real analytic in the base coordinates, the entries of the invertible matrix $G$ and their first derivatives.

    We include an argument for the interior real analyticity of $G$.
    The idea is to realize the values of $G$ near a given point as the values at this point of solutions of a family of Dirichlet problems depending analytically on a translation parameter.
    Take a ball of radius $\ell$ centered at the given point and rescale it to the unit ball.
    At the given smooth solution the linearization has first and zeroth order coefficients of size $O(\ell)$ and $O(\ell^2)$ in $C^{0,\alpha}$, respectively, for $0<\alpha<1$.
    On functions of class $C^{2,\alpha}$ with zero boundary values it is therefore a small perturbation of the Dirichlet Laplace isomorphism onto $C^{0,\alpha}$.
    Choose a smooth cutoff $\chi$ supported in the ball and equal to one near its center.
    Pull back the equation by $y\mapsto y+\chi(y)v$ for small real vectors $v$.
    The transformed equation depends analytically on $v$ and the unknown function with fixed boundary values, since the coefficients involve only fixed derivatives of $\chi$, matrix inversion and analytic functions.
    The analytic implicit function theorem gives a unique nearby solution analytic in $v$.
    The original solution composed with this map solves the same problem.
    Evaluation at the center gives real analyticity of $G$ there.

    \medskip
    \noindent\emph{Dilation and rotation.}
    Let $r=|\tau|$.
    Multiplication by $\bar\xi^q$ on $(p,q)$-forms for $\xi=\tau/r$ intertwines the Laplacians at scales $r$ and $\tau$ and fixes the top holomorphic component.
    Hence $G_\tau=G_r$ on the Morse locus and by continuity everywhere.
    Set $s=r/r_*\le1$, $\gamma=\sum_jw_j$, $R_s t=(s^{\rho_a}t^a)_a$ and $B_s=\operatorname{diag}(s^{-d_i})$.
    Under $z_j=s^{-w_j}y_j$ we have
    \begin{align*}
        r f_t(z)&=r_* f_{R_s t}(y),\\
        \phi_i(z)\Omega_z&=s^{-\gamma-d_i}\phi_i(y)\Omega_y .
    \end{align*}
    The pulled-back metric $\sum_j s^{-2w_j}|dy_j|^2$ is uniformly equivalent to the Euclidean metric for each fixed $s>0$.
    The lemma of Section~\ref{subsec:metric} applies along the segment of constant metrics.
    By Section~\ref{subsec:eval} the cohomology classes on the Morse locus are identified by the displayed transformation of their evaluations.
    Thus
    \begin{equation*}
        G_\tau(t)=s^{-2\gamma}B_s G(R_s t)B_s .
    \end{equation*}
    By continuity, this equality extends to the parameters for which the critical points coalesce.
    Notice that we have compared the two metrics for each fixed $s>0$.
    Hence we do not need a bound for the constants of equivalence as $s$ tends to zero.

    For real $\varphi$ put $T_\varphi t=(e^{i\rho_a\varphi}t^a)_a$.
    The unitary rotation $z_j=e^{iw_j\varphi}y_j$ takes $f_{T_\varphi t}(z)$ to $e^{i\varphi}f_t(y)$.
    Each $s_i$ acquires the phase $e^{i(\gamma+d_i)\varphi}$.
    The common volume phase cancels, giving \eqref{eq:rotation} below.

    Theorem~\ref{thm:weighted} now gives the continuation, its convergence and $D_0\mathbf1=0$.
    Its proof uses only the matrix identities just verified and flatness on the real slice.
    The equality $D_\tau\eta_0=0$ continues by uniqueness in the scale variables and passes to the limit.
    Flatness of $D_0$ follows from Theorem~\ref{thm:boundary}, and symmetry of $C_0$ follows from multiplication in \eqref{eq:residue}.
\end{proof}

We have thus obtained a distinguished parallel section of the boundary connection.
Indeed, if we take the class of the standard volume form at the origin as our initial value, its $D_0$-parallel extension is the class of the same volume form at every $t$.
It remains to see whether this section is the reduction of a primitive form.

\begin{thm}[Primitive form at a weighted boundary]\label{thm:primitive-form}
    Let $f_*$ be weighted homogeneous of degree one with an isolated critical point on Euclidean $\mathbb C^n$.
    Take a homogeneous Milnor basis $\phi_1=1,\ldots,\phi_\mu$ of degrees $d_i<1$ and the full unfolding $f_t=f_*+\sum_i t^i\phi_i$.
    Use the natural harmonic comparison in the frame $s_i=[\phi_i\Omega]$ for the standard volume form $\Omega$.
    Write $\mathbf1=s_1$ and let $\eta_0$ be the residue pairing.
    Assume the finite-scale hypotheses of Theorem~\ref{thm:weighted-boundary}.
    Let $D_0+\tau C_0$ be the resulting boundary pencil with $C_{0,X}$ multiplication by $[Xf_t]$.
    Then $D_0\mathbf1=0$.
    Parallel transport of $\mathbf1$ from the origin gives the reduction of a Saito primitive form.
    The induced Frobenius structure, including the Euler field and grading, is the one in Proposition~\ref{prop:comparison}.
\end{thm}

\begin{proof}
    Theorem~\ref{thm:weighted-boundary} gives $D_0\mathbf1=0$, so parallel transport of $\mathbf1$ at the origin gives the section $[\Omega]$ throughout the polydisk.
    Since all basis weights are less than one, the highest Milnor degree is less than one.
    This is the simple (ADE) range up to stable equivalence \cite[Section 5.1]{LLS}.
    The standard volume form represents the primitive form up to a nonzero constant \cite[Proposition 6.1]{LLS}.
    Its reduction is $\mathbf1$ after normalization, and the Kodaira--Spencer map is invertible near the origin.
    Proposition~\ref{prop:comparison} applies.
\end{proof}

A unit in the Milnor ring alone does not prescribe the higher residue conditions on a lift.
Here the classification supplies the lift.

More generally, if a boundary is known independently, rotation alone tests horizontality of the volume class.
Writing $\Theta_0=D_0-d$ in the polynomial frame, equivariance of the Chern matrices passes to the limit and gives
\begin{equation*}
    T_\varphi^*(\Theta_0)_{i1}=e^{-id_i\varphi}(\Theta_0)_{i1}.
\end{equation*}
Every holomorphic monomial $t^Pdt^a$ has strictly positive weight $\rho\cdot P+\rho_a$, so none can occur in this column.
This argument can fail for zero or negative parameter weights.

\subsection{A weighted criterion for the boundary}

We now prove the assertion concerning the Gram matrices used in the proof of Theorem~\ref{thm:weighted-boundary}.
The argument depends only on the transformation laws under dilation and rotation and the flatness of the family on the real slice.
We formulate it for a general holomorphic vector bundle and use a fixed scale $r_*>0$ as a reference.

\begin{thm}[Weighted Gram matrices]\label{thm:weighted}
    On a polydisk with coordinates $t^a$ of positive weights $\rho_a$, let $H_0$ have a holomorphic frame $s_i$ of weights $0\le d_i<1$, with $d_1=0$.
    Let $C_0$ be a holomorphic endomorphism-valued one-form and let $D_\tau$ be the Chern connection of a smooth metric $g_\tau$ on $H_0$.
    Fix $r_*>0$, set $s=|\tau|/r_*$, $R_s t=(s^{\rho_a}t^a)_a$ and $B_s=\operatorname{diag}(s^{-d_i})$.
    Suppose $\mathscr D_{\tau,\bar\tau}=D_\tau+\tau C_0+\bar\tau C_0^{\dagger_{g_\tau}}$ is flat along the base for $0<s\le1$.
    Assume the Gram matrix in the given frame is
    \begin{equation}\label{eq:weighted-G}
        G_\tau(t)=s^{-2\gamma}B_s G(R_s t)B_s
    \end{equation}
    with $\gamma$ real and $G$ real analytic and positive definite near zero.
    Assume also, for real $\varphi$, that
    \begin{equation}\label{eq:rotation}
        G_{ij}((e^{i\rho_a\varphi}t^a)_a)
        =e^{i(d_i-d_j)\varphi}G_{ij}(t).
    \end{equation}
    After shrinking the polydisk, the connection continues to a sector of the form in Theorem~\ref{thm:weighted-boundary} and satisfies the convergence hypotheses of Theorem~\ref{thm:boundary}.
    In this frame, writing $G(t,\tilde t)$ for the complexification in the two base arguments, the limit is
    \begin{equation}\label{eq:weighted-D}
        D_0=d+\bigl(\partial_tG(t,0)G(t,0)^{-1}\bigr)^T,
        \qquad D_0s_1=0 .
    \end{equation}
\end{thm}

\begin{proof}
    Put $\Theta=(\partial G\,G^{-1})^T$.
    For positive $s$ the connection matrix is $B_s^{-1}(R_s^*\Theta)B_s$.
    By \eqref{eq:rotation} the $(i,j)$ entry of $\Theta$, including its differential, has weight $d_j-d_i$.
    Thus every nonzero Taylor term $t^P\bar t^Qdt^a$ in this entry satisfies
    \begin{equation*}
        \rho\cdot P-\rho\cdot Q+\rho_a=d_j-d_i .
    \end{equation*}
    Its scale after conjugation by $B_s$ is exactly
    \begin{equation*}
        s^{d_i-d_j+\rho\cdot P+\rho\cdot Q+\rho_a}=s^{2\rho\cdot Q}.
    \end{equation*}
    In particular, since each $\rho_a$ is positive, a term has a nonzero limit if and only if $Q=0$.
    Thus we can compute the limiting Chern matrix by retaining the holomorphic terms in the Taylor expansion of $\Theta$.
    For $j=1$ the weight of such a term would have to be $-d_i\le0$, whereas every monomial $t^Pdt^a$ has positive weight.
    Hence the first column of the limiting matrix vanishes.
    This proves \eqref{eq:weighted-D} and also shows why the other columns need not vanish.

    For the continuation put $x=\tau\sigma/r_*^2$ and choose the branch of $\log x$ real on the positive axis in $|\arg x|<\theta<\pi$.
    Then $s=x^{1/2}$ on the real slice.
    Use the same powers $s^{\rho_a}$ on the two arguments $t^a$ and $\bar t^a$ in the complexified matrix $G$.
    On smaller polydisks the series and their first base derivatives converge normally for small $|s|$.
    In particular, the surviving Chern terms give the asserted $C^1_{\rm loc}$ limit.

    Let $\widetilde G$ be the matrix obtained from \eqref{eq:weighted-G} in this way.
    Off the real slice we continue the adjoint formula algebraically using $(\widetilde G^T)^{-1}\bar C_a^T\widetilde G^T$, where $C_a=C_0(\partial_{t^a})$.
    The scalar factor cancels.
    The complexified $G$ and its inverse have bounded first derivatives, since $G(0,0)$ is invertible.
    Put $d_{\max}=\max_i d_i$.
    Each of the two factors $B_s$ has norm at most $|s|^{-d_{\max}}$, and $B_s^{-1}$ is bounded.
    Thus the continued adjoint term, including its first base derivatives, is
    \begin{equation*}
        O(|\sigma|\,|s|^{-2d_{\max}})
        =O_\tau(|\sigma|^{1-d_{\max}}).
    \end{equation*}
    This tends to zero for fixed $\tau\ne0$.
    The curvature is holomorphic in the two scale variables and vanishes on an open part of the maximally totally real slice.
    Uniqueness gives vanishing near the slice and then throughout the sector, which is connected in the coordinates $(\tau,x)$.
\end{proof}

\subsection{The one-variable series}

\begin{thm}\label{thm:A}
    Let $m\ge2$ and consider the Euclidean unfolding
    \begin{equation*}
        f_t(z)=z^m/m+\sum_{a=0}^{m-2}t_a z^a .
    \end{equation*}
    In the frame $(z^jdz)_{0\le j\le m-2}$ the holomorphic boundary exists near $t=0$, preserves the residue pairing and satisfies $D_0[dz]=0$.
    The pullback by $[dz]$ gives the $A_{m-1}$ Frobenius structure with the signs of Proposition~\ref{prop:comparison}.
\end{thm}

\begin{proof}
    Put $d_j=j/m$, $\rho_a=1-a/m$ and $\gamma=1/m$, indexing the frame from zero.
    Each monomial $z^a$ in the unfolding has weight $a/m<1$.
    Thus all the deformations are relevant, and they give a strong deformation of the nondegenerate weighted homogeneous polynomial $z^m/m$.
    The harmonic comparison follows from \cite[Theorem~2.13]{FLY2}.
    For the flatness of the $tt^*$ connection we use \cite[Theorem~2.11]{FLY1}, where the twisted Laplacian is defined by $F$ and the Higgs field is given by the harmonic projection of multiplication by $\partial_iF$.
    Applied to $F=\tau f_t$ for fixed $\tau\ne0$, this gives the factor $\tau$ in the Higgs field $\tau C_0$.
    The coefficient $t_0$ of the constant monomial has no effect on the harmonic spaces.
    Multiplication of a $(p,q)$-form by $\bar\xi^q$, for $|\xi|=1$, intertwines the Laplacians for $r f_t$ and $\xi r f_t$ and fixes the holomorphic top component.
    Thus the Gram matrix depends on the scale only through $r$.
    Pullback by $z=r^{-1/m}y$ preserves the middle-degree norm and gives \eqref{eq:weighted-G}.
    Similarly $z=e^{i\varphi/m}y$ changes $f_{(e^{i\rho_a\varphi}t_a)_a}$ to $e^{i\varphi}f_t$ and multiplies $z^jdz$ by $e^{i(j+1)\varphi/m}$ in the new coordinate.
    The common phase cancels in the pairing, giving \eqref{eq:rotation}.

    We give a direct proof of the real analyticity of the metric at unit scale, including at $t=0$ where the central polynomial has a multiple critical point for $m>2$.
    The quadratic form domain of the Laplacian is
    $H^1\cap L^2(|z|^{2m-2}dV)$ componentwise.
    Indeed the leading potential is a positive multiple of $|z|^{2m-2}$ and all lower powers are bounded by $\epsilon|z|^{2m-2}+C_\epsilon$.
    The Hessian term has degree at most $m-2$.
    The difference from the central form is a polynomial in $t,\bar t$ with coefficients bounded from this domain to its dual and tends to zero in that norm.
    On a small circle separating zero from the remaining spectrum the central resolvent maps the dual form domain to the form domain boundedly, by the spectral theorem.
    A Neumann series gives a real-analytic contour projection.
    Its rank is $m-1$, equal to the dimension of the kernel throughout the real family, so it is the harmonic projection.

    Fix a cutoff $\chi$ equal to one on a disk containing all the critical points for small $t$.
    For $0\le j\le m-2$ use the closed compact representative
    \begin{equation*}
        z^jdz-\bar\partial_{f_t}\left(\frac{(1-\chi)z^j}{f'_t(z)}\right).
    \end{equation*}
    Outside that disk the denominator is nonzero, and the expression vanishes off the support of $\chi$.
    It varies real analytically in $L^2$ and agrees with $z^jdz$ near the critical set.
    Projecting gives a real-analytic harmonic frame with invertible Gram matrix.
    To check its holomorphic structure, denote the compact representative by $v_j$ and the harmonic projection by $P_0$.
    The forms $v_j$ are holomorphic in the parameters and $v_j-P_0v_j$ is $\bar\partial_{f_t}$-exact.
    One may take as primitive $\bar\partial_{f_t}^\dagger$ applied to the reduced inverse of the Laplacian on $v_j$.
    This inverse is real analytic into the form domain by the same resolvent argument, subtracting the kernel projection.
    Differentiating in $\bar t_a$ gives an exact form because $\bar\partial_{f_t}$ depends holomorphically on $t$.
    The differentiated identity holds distributionally with both the primitive and its differential in $L^2$.
    Thus $P_0\partial_{\bar t_a}(P_0v_j)=0$, so the polynomial frame is holomorphic for the projected connection.
    Theorem~\ref{thm:weighted} gives the boundary and $D_0[dz]=0$.
    For the residue pairing the finite-scale argument of Theorem~\ref{thm:weighted-boundary} applies at every fixed scale, including one.
    In this example the total residue of a polynomial numerator is the coefficient of $z^{m-2}$ in its remainder modulo the monic polynomial $f'_t$, by the residue at infinity.
    Thus the pairing stays holomorphic through collisions and is parallel for $D_0$.
    The primitive form is $dz$ up to a constant \cite[Proposition 6.1]{LLS}, so Proposition~\ref{prop:comparison} gives the result.
\end{proof}

\begin{ex}[A nonzero boundary connection matrix]\label{ex:quartic}
    For $f=z^4/4+az^2+bz+c$, use the frame $(1,z,z^2)$ in the volume form $dz$.
    Reduction modulo $z^3+2az+b$ gives
    \begin{equation*}
        \eta_0=\begin{pmatrix}0&0&1\\0&1&0\\1&0&-2a\end{pmatrix}.
    \end{equation*}
    The weight condition in Theorem~\ref{thm:weighted} allows only a constant multiple of $da$ from $z^2$ to $1$.
    Parallelism of $\eta_0$ gives $-2\,da=2\eta_0(D_0[z^2],[z^2])$.
    Hence $D_0[z^2]=-da\,\mathbf1$ and the parallel frame is $(1,z,z^2+a)$.
    Discarding every term of the Chern matrix would already give the wrong answer in this example.
\end{ex}

\begin{crl}\label{cor:cdv-A}
    For the unfolding $f_t=z^m/m+\sum_{a=0}^{m-2}t_a z^a$ of Theorem~\ref{thm:A}, let $g_1$ denote the unit-scale harmonic metric and $\kappa_1$ conjugation of harmonic forms.
    Put $h=(2\pi)^{-1}g_1$ and $\kappa=-\kappa_1$.
    The pullbacks of $h$ and $\kappa$ by the period map of $[dz]$ give a CDV structure on the boundary Frobenius manifold.
\end{crl}

\begin{proof}
    Put $d_i=i/m$ and $\rho_i=1-d_i$.
    The pairing calculation in Theorem~\ref{thm:A} gives $h(\cdot,\kappa\cdot)=\eta_0$.
    In the coordinates $t_a$, $\mathbb I(\partial_{t_a})=-[z^a dz]$, $e=-\partial_{t_0}$ and $E=\sum_a\rho_a t_a\partial_{t_a}$.
    The charge is $2q=1-2/m$.
    Indeed the residue entry for $z^i,z^j$ has weight $d_i+d_j-(1-2/m)$ by polynomial division, giving $\mathcal L_Eg^{\rm F}=(2-2q)g^{\rm F}$.
    The Chern matrix has zero $dt_0$ coefficient, so the unit test in Proposition~\ref{prop:cdv} holds.
    Write $h^{\rm F}=\mathbb I^*h$.
    Equation~\eqref{eq:rotation} gives $\mathcal L_{E-\bar E}h^{\rm F}=0$, since $d_i-d_j+\rho_i-\rho_j=0$.
    In a holomorphic coordinate frame, metric compatibility gives
    \begin{equation*}
        (\mathcal L_{E-\bar E}h^{\rm F})(X,Y)
        =h^{\rm F}(P X,Y)-h^{\rm F}(X,P Y),
        \quad P=D^{h,{\rm F}}_E-\mathcal L_E.
    \end{equation*}
    Hence $P$ is Hermitian self-adjoint.
    Thus $Q$ in Proposition~\ref{prop:cdv} is self-adjoint.
    Finally $Q=V+(D^h-D_0)_E$ and holomorphicity of $E,V,D_0$ give
    \begin{equation*}
        D^h_{\bar X}Q=F_{D^h}(\bar X,E)
        =[C_{0,E},C_{0,X}^{\dagger_h}]=-[U,C_{0,X}^{\dagger_h}].
    \end{equation*}
    Taking adjoints verifies the last equation of \eqref{eq:cdv-test}.
\end{proof}

\section{The semi-classical limit on a complete K\"ahler manifold}\label{sec:holim}

In this section we study the semi-classical behavior of the $tt^*$ metric associated with an LG model on a complete K\"ahler manifold.
We first fix the deformation parameter $t$ and write $f=f_t$.
Suppose that all the critical points of $f$ are Morse.
As in the study of the Witten deformation, we shall construct a basis of harmonic forms whose elements concentrate near the corresponding critical points on the scale $r^{-1/2}$ as $r=|\tau|$ tends to infinity.

In order to compute the $tt^*$ metric in the evaluation frame of Section~\ref{sec:prelim}, we need to determine the normalization of these harmonic forms.
For this purpose we use the invariance of the inner product proved in Section~\ref{subsec:metric}.
By changing the K\"ahler metric near each critical point, we can arrange that the metric is constant and the superpotential is quadratic up to an additive constant in the same local coordinates.
We then construct closed forms from the Gaussian solutions of the quadratic models.
Since harmonic projection preserves the evaluations of closed forms by \eqref{eq:reduced-eval}, we can compute the metric in the prescribed frame with an exponentially small error.

We also compute the bilinear pairing at a fixed nonzero scale.
Finally, allowing the critical points to vary with $t$, we estimate the first derivatives of the $tt^*$ metric and obtain the limiting Chern connection.

Let $M$ be a complete K\"ahler manifold of complex dimension $n$.
Unless otherwise specified, all norms and real covariant derivatives in this section are taken with respect to the given metric on $M$.
Fix a holomorphic volume frame $\Omega$ near the critical points, and use the Hessian determinants $h_k$ in volume coordinates as in Section~\ref{sec:prelim}.
Assume that the critical points $p_1,\ldots,p_\mu$ are finite in number and are all Morse.
For the large-scale estimates assume also that
\begin{equation}\label{eq:tame}
    |df|\ge c_0\quad\text{off a compact set},\qquad
    |\Hess_{\mathbb R}(2\operatorname{Re} f)|\le C(1+|df|^2)
\end{equation}
for some $c_0,C>0$.
The exact bilinear pairing in Theorem~\ref{thm:eta-exact} requires only the evaluation isomorphisms for the two opposite twists at the chosen scale.
For a middle-degree form, evaluation at $p_k$ means evaluation of the coefficient of its $(n,0)$ component in the volume frame $\Omega$.
For a fixed potential abbreviate $\bar\partial_{\tau f},\Delta_{\tau f},\mathcal H_{\tau f}$ by $\delta_\tau,\Delta_\tau,\mathcal H_\tau$ and write $\Pi_\tau$ for the harmonic projection, denoted by $P_0$ at fixed scale.
The harmonic metric is $g_\tau(\alpha,\beta)=\int_M\alpha\wedge *\bar\beta$.

\subsection{Harmonic representatives and a spectral estimate}

Let $r>0$ and put $\Phi=2\operatorname{Re}f$.
Recall that the sum of $\delta_r$ and its complex conjugate is the Witten deformation $d+r\,d\Phi\wedge$ of the de Rham differential.
By the K\"ahler identities in Section~\ref{subsec:metric}, the Laplacians of the two summands coincide.
Moreover, taking the commutator of the adjoint Lefschetz operator with the square of each differential, we see that the mixed anticommutators with the opposite adjoints vanish.
Hence the Laplacian of the Witten deformation is twice the twisted Laplacian, and we have
\begin{equation}\label{eq:witten}
    2\Delta_r=\Delta_d+r^2|d\Phi|^2+r\,\mathscr H_\Phi ,
\end{equation}
where $\Delta_d$ is the Hodge Laplacian and $\mathscr H_\Phi$ is the Hessian action on forms.
The term $\mathscr H_\Phi$ comes from the cross anticommutators of $d$ with contraction by $\nabla\Phi$ and of $d^\dagger$ with exterior multiplication by $d\Phi$.
In this and subsequent sections, for $|\xi|=1$ let $S_\xi$ act on $(p,q)$ forms by multiplication by $\bar\xi^q$.
The unitary map $S_\xi$ satisfies $S_\xi\delta_r=\bar\xi\,\delta_{\xi r}S_\xi$.
It therefore intertwines the Laplacians and leaves the $(n,0)$ component unchanged.

For the complex oscillator and the harmonic comparison, see also \cite[Sections 2.2 and 2.5]{FanSpec}.
At $p_k$ choose holomorphic coordinates centered there, unitary at the center, with quadratic part $Q(y)=\sum_j s_j y_j^2/2$, $s_j>0$.
These coordinates exist by the Takagi factorization of the complex Hessian.
For the twist by $Q$, the quadratic Witten oscillator has one zero mode, of total degree $n$, and a positive spectral gap.
This follows by taking products of the real one-dimensional oscillators for the positive and negative directions of $2\operatorname{Re}Q$.
In the complex coordinates its zero mode with top holomorphic component equal to $dy_1\wedge\cdots\wedge dy_n$ at $0$ is
\begin{equation}\label{eq:gaussian}
    a_Q(y)=e^{-\sum_j s_j|y_j|^2}
    \bigwedge_{j=1}^n(dy_j-d\bar y_j).
\end{equation}
In one variable $\bar\partial+s y\,dy\wedge$ annihilates this form and its adjoint also annihilates it.
The general assertion follows from the product decomposition.
The norm in \eqref{eq:gaussian} is
\begin{equation}\label{eq:gaussian-norm}
    \|a_Q\|^2=(2\pi)^n\Big/\prod_j s_j .
\end{equation}
Indeed, in each complex coordinate the squared norm of $dy_j-d\bar y_j$ is $4$, and the integral of the squared Gaussian is $\pi/(2s_j)$.
Multiplying these factors over all the coordinates gives the desired formula.

The local oscillator at each critical point has a one-dimensional kernel.
We shall use this fact to obtain an upper bound for the dimension of the spectral subspace of $\Delta_r$ corresponding to small eigenvalues.
For the lower bound, we use the compactly supported closed forms $\Gamma_{r,k,1}$ constructed in \eqref{eq:compact-representative}.
By \eqref{eq:reduced-eval}, their classes are linearly independent in the reduced cohomology.

\begin{lm}\label{lm:gap}
    Let $f$ be holomorphic on a complete K\"ahler manifold $M$ of dimension $n$, with finitely many critical points $p_1,\ldots,p_\mu$, all Morse.
    Let $\Omega$ be a holomorphic volume frame near them.
    For $r>0$, let $\Delta_r$ be the Laplacian of the closed $L^2$ differential $\bar\partial+r\,df\wedge$, and let $\mathcal H_r=\ker\Delta_r$.
    Assume the two bounds \eqref{eq:tame}.
    Then there exist $c>0$ and $r_0>0$ such that for every $r\ge r_0$, the spectral subspace of $\Delta_r$ for $[0,cr)$ is its kernel, which has dimension $\mu$ and is concentrated in degree $n$.
    Evaluating the coefficient of the $(n,0)$ component in the volume frame $\Omega$ at $p_1,\ldots,p_\mu$ defines an isomorphism $\mathcal H_r\to\mathbb C^\mu$.
\end{lm}

\begin{proof}
    We first prove that the dimension of the spectral subspace corresponding to $[0,cr)$ is at most $\mu$ for a sufficiently small constant $c>0$ independent of $r$.
    The idea is to compare $\Delta_r$ with the quadratic oscillators near the critical points and to estimate the potential from below on the complement of these neighborhoods.
    Choose a smooth partition of unity in squares with local pieces supported in balls of radius $2r^{-2/5}$ about the critical points and an exterior piece supported outside the balls of radius $r^{-2/5}$.
    Use coordinates unitary at each center, and identify forms isometrically with Euclidean forms using a smooth orthonormal frame and the square root of the density ratio.
    The identification is the identity at the center.
    The first derivatives of the cutoffs are bounded by a constant times $r^{2/5}$, independently of $r$.
    In the local balls the difference between the zero-order potentials of \eqref{eq:witten} and of the quadratic models is
    \begin{equation*}
        O(r^2|z-p_k|^3+r|z-p_k|)=O(r^{4/5}),
    \end{equation*}
    uniformly on the supports of the local pieces.
    We next estimate the error arising from the variation of the coefficients of the Hodge Laplacian.
    On a ball of radius $2\ell$, $\ell=r^{-2/5}$, the second-order coefficients of $\Delta_d$ differ from the frozen ones by $O(\ell)$.
    The first- and zeroth-order coefficients are bounded on a fixed neighborhood.
    Integration by parts and $2ab\le\ell a^2+\ell^{-1}b^2$ bound the difference of the kinetic forms on a localized vector $v$ by
    \begin{equation*}
        C\ell\|\nabla_{\rm eucl}v\|^2+C\ell^{-1}\|v\|^2.
    \end{equation*}
    If $P_{r,k}$ is the Euclidean quadratic model for $2\Delta_r$, the gradient norm squared is bounded by $\langle P_{r,k}v,v\rangle+Cr\|v\|^2$, since the quadratic scalar potential is nonnegative.
    Thus the localized lower bound is $(1-C\ell)P_{r,k}-Cr^{4/5}$ in quadratic form sense.

    By Taylor expansion at the simple zeros of $df$, there are constants $c_{\rm loc},C_{\rm loc}>0$ such that
    \begin{equation*}
        c_{\rm loc}|z-p_k|\le |df(z)|\le C_{\rm loc}|z-p_k|
    \end{equation*}
    in fixed neighborhoods of the critical points, uniformly in $k$ and $z$ there.
    On the exterior support in these neighborhoods the distance to the center is at least $r^{-2/5}$.
    Elsewhere on a fixed compact set $|df|$ is bounded away from zero.
    Thus on the compact part of the exterior support the scalar potential is at least $c_{\rm ext}r^{6/5}$ with $c_{\rm ext}>0$ independent of $r$.
    The Hessian term is $O(r)$ on bounded sets.
    At infinity \eqref{eq:tame} and the lower bound for $|df|$ allow the Hessian term to be absorbed into the scalar potential for large $r$.
    Thus the full exterior potential has a lower bound of order $r^{6/5}$.

    On the orthogonal complement of its zero mode, each quadratic oscillator has spectral gap at least $c_{\rm osc}r$, with $c_{\rm osc}>0$ independent of the critical point and $r$.
    Impose the $\mu$ linear conditions that each localized form be orthogonal to the corresponding zero mode.
    The localization identity for the scalar principal part of \eqref{eq:witten} gives an error bounded by $O(r^{4/5})$ times the squared norm.
    For large $r$ the quadratic form of $\Delta_r$ is therefore bounded below by $cr$ times the squared norm on a subspace of codimension at most $\mu$, where $c$ is independent of the form and $r$.
    The spectral subspace below $cr$ has dimension at most $\mu$.

    To obtain the opposite inequality, consider the harmonic projections of the closed forms $\Gamma_{r,k,1}$ constructed in volume coordinates.
    By \eqref{eq:reduced-eval}, the evaluation of $\Pi_r\Gamma_{r,k,1}$ at $p_j$ is $\delta_{jk}$.
    Thus we have obtained $\mu$ linearly independent harmonic forms of degree $n$.
    By the upper bound just proved, they form a basis of the entire spectral subspace corresponding to $[0,cr)$.
    This proves the spectral estimate as well as the assertion concerning the evaluation map.
\end{proof}

The evaluation map in Lemma~\ref{lm:gap} identifies the middle-degree harmonic space with the top Koszul quotient in the volume frame $\Omega$.
Intrinsically the quotient is $K_M\otimes\mathcal O_{\operatorname{Crit}(f)}$, where $K_M$ is the canonical bundle and $\operatorname{Crit}(f)$ is the critical scheme.
The volume frame identifies this quotient with the algebra of functions on the critical scheme.
On a parameter chart in the Morse locus with locally labeled critical points, the corresponding evaluation frame of the Jacobi bundle is holomorphic.
We use the holomorphic structure transferred by this identification when taking the Chern connection of the harmonic metric.

\subsection{The leading Hermitian metric}

\begin{thm}\label{thm:tt-matrix}
    Let $M,f,\Omega,p_k$ satisfy Lemma~\ref{lm:gap} and let $h_k$ denote the complex Hessian determinant in volume coordinates at $p_k$.
    For $\tau\ne0$ put $r=|\tau|$ and use the Hermitian metric $g_\tau(\alpha,\beta)=\int_M\alpha\wedge *\bar\beta$.
    For holomorphic functions $A,B$ near the critical points, let $\alpha_{\tau,A},\alpha_{\tau,B}$ denote harmonic forms with evaluation values $A(p_k),B(p_k)$ in $\Omega$.
    Then the two harmonic representatives exist uniquely for all sufficiently large $|\tau|$, and
    \begin{equation}\label{eq:tt-asymp}
        \lim_{|\tau|\to\infty}|\tau|^n\,g_\tau(\alpha_{\tau,A},\alpha_{\tau,B})
        =(2\pi)^n\sum_{k=1}^{\mu}\frac{A(p_k)\overline{B(p_k)}}{|h_k|}.
    \end{equation}
    In fact the error in the rescaled pairing in \eqref{eq:tt-asymp} is $O(e^{-cr})$ for some $c>0$.
\end{thm}

\begin{proof}
    Since $S_\xi$ is unitary and preserves the $(n,0)$-component of a form, it suffices to consider $\tau=r>0$.
    The existence and uniqueness of the harmonic representatives follow from Lemma~\ref{lm:gap}.
    The same lemma implies that the reduced cohomology vanishes outside the middle degree.
    We can therefore apply the lemma of Section~\ref{subsec:metric} to replace the original K\"ahler metric by a uniformly equivalent one without changing the inner products of the classes under consideration.
    We choose the new metric as follows.

    \medskip
    \noindent\emph{The local metric.}
    In holomorphic Morse coordinates $w$ centered at $p_k$ write
    \begin{equation*}
        f=f(p_k)+\tfrac12\sum_j w_j^2,\qquad
        \Omega=b_k(w)\,dw_1\wedge\cdots\wedge dw_n.
    \end{equation*}
    The Hessian transformation law gives $|b_k(0)|^2=|h_k|^{-1}$.
    Subtracting the pluriharmonic Taylor terms of order at most two from a local K\"ahler potential leaves $P_2+R$, where $P_2$ is a positive Hermitian quadratic form and $R=O(|w|^3)$.
    Choose a smooth cutoff $\chi$ supported in the unit ball and equal to one near zero.
    Replace the potential by
    \begin{equation*}
        P_2+R-\chi(w/\delta)R .
    \end{equation*}
    The first two derivatives of $R$ are $O(|w|^2)$ and $O(|w|)$, so the second derivatives of the change are $O(\delta)$.
    For small fixed $\delta$ the metric remains positive, is constant near the center and agrees with the original metric outside the ball.
    Make these changes in disjoint balls.
    The modified metric is complete and uniformly equivalent to the original one.
    It still satisfies \eqref{eq:tame}, so Lemma~\ref{lm:gap} gives a gap of order $r$ for this metric as well.

    \medskip
    \noindent\emph{A closed Gaussian representative.}
    Choose $w=L y$ making the constant metric Euclidean and the Hessian $L^TL=\operatorname{diag}(s_j)$ with $s_j>0$.
    Put
    \begin{equation*}
        U_k=b_k(0)\det L\, e^{-r\sum_j s_j|y_j|^2}
        \bigwedge_{j=1}^n(dy_j-d\bar y_j).
    \end{equation*}
    This is the zero mode of \eqref{eq:gaussian} at scale $r$ with evaluation one in $\Omega$.
    By \eqref{eq:gaussian-norm} its squared norm on the full Euclidean model is
    \begin{equation*}
        |b_k(0)\det L|^2\prod_j\frac{2\pi}{r s_j}
        =\left(\frac{2\pi}{r}\right)^n|h_k|^{-1},
    \end{equation*}
    since $|\det L|^2=\prod_j s_j$.

    In order to extend $U_k$ to a form on $M$, we multiply it by a smooth cutoff function $\psi$ which is equal to one near the origin and supported in the region where the metric is constant.
    The resulting form $\psi U_k$ is in general no longer closed, since $\delta_r(\psi U_k)=\bar\partial\psi\wedge U_k$.
    We shall correct it by a form supported in the annulus where $\psi$ varies.
    Since $df$ does not vanish on this annulus, we can choose a smooth $(1,0)$ vector field $W$ in a neighborhood of the annulus such that $df(W)=1$.
    Put $V=r^{-1}\iota_W$ and $T=\bar\partial V+V\bar\partial$.
    Then
    \begin{equation*}
        \delta_r V+V\delta_r=1+T,\qquad H=V(1+T)^{-1}.
    \end{equation*}
    The operator $T$ has order zero and raises antiholomorphic degree, so the inverse is a finite sum.
    Since $1+T$ commutes with $\delta_r$, we have $\delta_r H+H\delta_r=1$.
    Thus the form
    \begin{equation*}
        v_k=\psi U_k-H(\bar\partial\psi\wedge U_k)
    \end{equation*}
    is closed and still has evaluation one at $p_k$.
    The correction is supported on the annulus and is extended by zero.

    \medskip
    \noindent\emph{Harmonic projection.}
    On the annulus the Gaussian and its first derivatives are exponentially small, while the coefficients of $H$ and their first derivatives grow at most polynomially in $r$.
    With adjoints and norms for the modified metric this gives
    \begin{equation*}
        \|\delta_r^\dagger v_k\|\le Ce^{-cr},\qquad
        \langle v_i,v_j\rangle
        =\delta_{ij}(2\pi/r)^n|h_i|^{-1}+O(e^{-cr}).
    \end{equation*}
    Here and below we may decrease $c>0$ to absorb fixed powers of $r$.
    For the modified harmonic projection $\widetilde\Pi_r$, closedness and the spectral gap give
    \begin{equation*}
        c_1r\|(1-\widetilde\Pi_r)v_k\|^2
        \le\|\delta_r^\dagger v_k\|^2 .
    \end{equation*}
    By \eqref{eq:reduced-eval}, the harmonic forms $\widetilde\Pi_r v_k$ and $\widetilde\Pi_r\Gamma_{r,k,1}$ have the same evaluations at all the critical points.
    It follows from Lemma~\ref{lm:gap} that they coincide.
    Thus the above estimate gives the Gram matrix in the evaluation frame for the modified metric.
    By the invariance of the middle-degree inner product, the same estimate holds for the original metric.
    Taking linear combinations with coefficients $A(p_k)$ and $B(p_k)$, respectively, we obtain the desired result.
\end{proof}

For example, when $f=z^2/2$, the representative of $dz$ at $r>0$ is $e^{-r|z|^2}(dz-d\bar z)$, with squared norm $2\pi/r$.
If $f=z^m/m$ with $m>2$, a dilation instead gives a squared norm proportional to $r^{-2(j+1)/m}$ for the class $z^jdz$ with $0\le j\le m-2$.
This follows by pulling back under $z=r^{-1/m}y$ and using scale invariance of the middle-degree norm.
Thus the Morse scale need not extend across a degenerate fiber.

\subsection{The exact bilinear pairing and the real structure}

We have computed the leading term of the Hermitian metric as $|\tau|$ tends to infinity.
For the complex bilinear pairing associated with the real structure, we can obtain an exact formula without taking the semi-classical limit.

Indeed, for any $\tau\ne0$, the K\"ahler identities applied to the real potential $2\operatorname{Re}(\tau f)$ imply that complex conjugation preserves $\mathcal H_\tau$.
Denote the induced real structure by $\kappa_\tau$.
Since $\kappa_\tau(\alpha)=\bar\alpha$, the associated bilinear pairing is given by $\eta_\tau(\alpha,\beta)=g_\tau(\alpha,\kappa_\tau\beta)=\int_M\alpha\wedge *\beta$.

\begin{thm}\label{thm:eta-exact}
    Let $f$ be holomorphic on a complete K\"ahler manifold $M$ of dimension $n$, with finitely many critical points $p_k$ and a holomorphic volume frame $\Omega$ near them.
    Write $h_k$ for the complex Hessian determinants in volume coordinates.
    For a fixed $\tau\ne0$, let $\delta_{\pm\tau}=\bar\partial\pm\tau\,df\wedge$ on the closed $L^2$ complexes.
    Write $\eta_\tau(\alpha,\beta)=\int_M\alpha\wedge *\beta$, where $*$ is the Hodge star of $M$.
    For holomorphic functions $A,B$ near the critical points, let $\alpha_{\tau,A},\alpha_{\tau,B}$ be the middle-degree harmonic representatives specified by their evaluation values in $\Omega$.

    Assume the critical points are Morse and that evaluation of the top holomorphic component at $p_1,\ldots,p_\mu$ identifies each middle-degree harmonic space with $\mathbb C^\mu$.
    Then
    \begin{equation}\label{eq:eta-exact}
        \eta_\tau(\alpha_{\tau,A},\alpha_{\tau,B})=
        (-1)^n(2\pi)^n\,\tau^{-n}\sum_{k=1}^{\mu}\frac{A(p_k)B(p_k)}{h_k}.
    \end{equation}
\end{thm}

\begin{proof}
    Section~\ref{subsec:eval} gives a continuous wedge pairing of the reduced cohomologies for the opposite twists.
    By the integration identity there, the Hodge star followed by conjugation interchanges the harmonic spaces of these twists.
    Conjugation itself preserves each harmonic space by the K\"ahler identities of Section~\ref{subsec:metric}.
    Hence $*\alpha_{\tau,B}$ is harmonic for $\delta_{-\tau}$.
    In degree $n$ the star preserves types and acts on $(n,0)$-forms by $\epsilon_n=(-1)^{n(n-1)/2}(-i)^n$.
    Thus the evaluation of $*\alpha_{\tau,B}$ at $p_k$ is $\epsilon_n B(p_k)$.

    By the assumed evaluation isomorphism and \eqref{eq:reduced-eval}, the class of $*\alpha_{\tau,B}$ is represented by $\sum_k\epsilon_n B(p_k)\Gamma_{-\tau,k,1}$.
    Pairing this sum with $\alpha_{\tau,A}$ and using \eqref{eq:reduced-eval} again gives
    \begin{equation*}
        \int_M\alpha_{\tau,A}\wedge *\alpha_{\tau,B}
        =\epsilon_n c_n\tau^{-n}
        \sum_k\frac{A(p_k)B(p_k)}{h_k}.
    \end{equation*}
    The product $\epsilon_n c_n=(-1)^n(2\pi)^n$ gives the claimed normalization.
    The opposite-twist computation is the local form of the pairing comparison in \cite[Appendix A]{FLY1}.
\end{proof}

For a Morse potential satisfying \eqref{eq:tame}, Lemma~\ref{lm:gap} and the maps $S_\xi$ give the harmonic comparison in Theorem~\ref{thm:eta-exact} for all sufficiently large $|\tau|$.
Under these hypotheses, let $G_\tau$ and $G^\eta_\tau$ denote the Gram matrices of $g_\tau$ and $\eta_\tau$, respectively.
Write $\kappa_\tau(v)=K_\tau\bar v$ in the evaluation frame.
Then $G_\tau=G^\eta_\tau K_\tau$ and $K_\tau\bar K_\tau=I$.
If $\tau=r\xi$ with $|\xi|=1$, Theorems~\ref{thm:tt-matrix} and \ref{thm:eta-exact} give
\begin{equation}\label{eq:kappa-asym}
    K_\tau=(-1)^n\xi^n\operatorname{diag}(h_k/|h_k|)+o(1).
\end{equation}
This leading matrix satisfies the involution identity.

For the remainder of the paper, write $\eta_\infty,g_\infty,\kappa_\infty$ for the normalized Morse data.
For fiber vectors $a=(a_k)_k$ and $b=(b_k)_k$ in the evaluation frame these are
\begin{equation}\label{eq:normalized-pairings}
    \begin{gathered}
        \eta_\infty(a,b)=\sum_k\frac{a_kb_k}{h_k},\qquad
        g_\infty(a,b)=\sum_k\frac{a_k\bar b_k}{|h_k|},\\
        (\kappa_\infty b)_k=(h_k/|h_k|)\bar b_k .
    \end{gathered}
\end{equation}
They satisfy $g_\infty=\eta_\infty(\cdot,\kappa_\infty\cdot)$.

\subsection{The diagonal structure on the Morse locus}\label{sec:morse}

We now consider a deformation $f_t$ of the superpotential and restrict ourselves to a coordinate neighborhood in the Morse locus on which we can label the critical points $p_k(t)$.
Let $u_k(t)=f_t(p_k(t))$ be the corresponding critical values.
As we have seen in Section~\ref{sec:prelim}, $Xu_k=(Xf_t)(p_k(t))$.
It follows that the normalized Higgs field and its adjoint with respect to $g_\infty$ are given in the evaluation frame by
\begin{equation}\label{eq:higgs-morse}
    C_0=\operatorname{diag}(du_k),\qquad
    C_0^{\dagger_\infty}=\operatorname{diag}(d\bar u_k).
\end{equation}
The operator associated with $\partial_{t^i} f_{\tau,t}$ acts by multiplication by $\tau\,\partial_{t^i}f_t$ on classes.
Whenever the projected multiplication is defined on harmonic representatives, its $(n,0)$ evaluations give this action, since harmonic projection preserves evaluation on closed forms.
The normalization by $\tau^{-1}$ is therefore exact on classes.

Applying the Chern matrix formula of Section~\ref{sec:prelim} to $g_\infty$ gives its Chern connection $D_\infty$ along $S$ in the evaluation frame,
\begin{equation}\label{eq:chern-sc}
    D_\infty=d-\tfrac12\operatorname{diag}(d\log h_k),
\end{equation}
where $d\log h_k=h_k^{-1}dh_k$.
We use $D_\infty$ with this meaning throughout.
On choosing local square roots of $h_k$, multiplying the $k$th evaluation vector by $\sqrt{h_k}$ gives a parallel frame.
In this frame, both Gram matrices are the identity and $\kappa_\infty$ is coordinate conjugation.
Consequently $D_\infty$ is flat and preserves $\eta_\infty$ and $\kappa_\infty$.
The diagonal form \eqref{eq:higgs-morse} and closedness of $du_k$ give the compatibility equations \eqref{eq:holomorphic-eq} for the pair $(D_\infty,\eta_\infty)$.
The endomorphisms $U=-\operatorname{diag}(u_k)$ and $V=0$ satisfy \eqref{eq:grading}.
These data give a local Frobenius-type structure on the Morse locus.
The identification of this connection with the holomorphic boundary connection is a separate question, treated in Section~\ref{subsec:connection-comparison}.

In order to show that $D_\infty$ is indeed the limit of the Chern connections $D_\tau$, we need to differentiate the Gram matrix with respect to the deformation parameters.
Theorem~\ref{thm:tt-matrix} gives an estimate for each fixed $t$.
We shall first show that this estimate is uniform on compact subsets of the Morse locus.
We then return to the original K\"ahler metric on $M$ to estimate the derivatives of the harmonic projection.

\begin{thm}[Differentiable Morse asymptotics]\label{thm:differentiable}
    Let $M$ be a complete K\"ahler manifold of dimension $n$ and $F:M\times S\to\mathbb C$ holomorphic over a labeled Morse parameter chart $S$, with a holomorphic volume frame near the critical set.
    Put $r=|\tau|$ and let $G_\tau$ be the harmonic Gram matrix in the evaluation frame.
    For the Hessian determinants $h_k(t)$ in volume coordinates put
    \begin{equation*}
        G_\infty=\operatorname{diag}(|h_k|^{-1}),\qquad
        R(r,t)=\frac{r^n}{(2\pi)^n}G_\tau(t)-G_\infty(t).
    \end{equation*}
    Assume the large-scale harmonic Gram matrices in the evaluation frame vary smoothly on $S$.
    Assume on each compact subset of $S$ that the critical points stay separated and the bounds \eqref{eq:tame} hold uniformly with a common compact set in $M$.
    For each positive-order derivative of $df_t$ in space or parameters, including mixed derivatives, assume a uniform bound by a constant times $1+|df_t|$.
    We use covariant derivatives on $M$ and coordinate derivatives on the parameter chart.
    Then for each compact $K\subset S$ there is $c>0$ such that
    \begin{equation}\label{eq:exponential}
        \|R(r,\cdot)\|_{C^1(K)}
        +\|r\partial_r R(r,\cdot)\|_{C^0(K)}=O(e^{-cr}).
    \end{equation}
    The estimate is uniform in the argument of $\tau$.
    In particular, for every integer $N\ge0$ the expansion
    \begin{equation*}
        \frac{r^n}{(2\pi)^n}G_\tau=\sum_{j=0}^N r^{-j}G_j+R_N
    \end{equation*}
    holds with $G_0=G_\infty$, $G_j=0$ for $j\ge1$ and $R_N=R$.
    The remainder and the derivatives in \eqref{eq:exponential} are $O_N(r^{-N-1})$.
\end{thm}

\begin{proof}
    Since the unitary maps $S_\xi$ preserve evaluation, we have $G_\tau=G_r$.
    Put $\Phi_t=2\operatorname{Re}f_t$.
    It suffices to prove the estimate on a sufficiently small coordinate neighborhood of each point of $K$.
    We may therefore assume that $K$ is contained in the interior of a compact subset $K'$ of such a neighborhood.

    The proof consists of two estimates.
    We first obtain a uniform exponential bound for $R$ on $K'$.
    For the second derivatives of $R$ we shall only need a polynomial bound in $r$.
    Combining the two estimates by Taylor's formula, we obtain the exponential estimate for the first derivatives.

    \medskip
    \noindent\emph{Uniform localization.}
    For the original metric write $\Delta_{r,t}$ for the twisted Laplacian at $r f_t$ and $\Pi_{r,t}$ for its harmonic projection.
    The proof of Lemma~\ref{lm:gap} gives, uniformly on $K'$,
    \begin{equation*}
        \operatorname{Spec}(\Delta_{r,t})\subset\{0\}\cup[c_1r,\infty)
    \end{equation*}
    for $r$ sufficiently large and some $c_1>0$.
    Indeed, the labeled critical points stay in a common compact set and their Hessians have singular values bounded away from zero.
    The local Taylor estimates and oscillator gaps are therefore uniform.
    Away from fixed disjoint neighborhoods of the centers, compactness gives a positive lower bound for $|df_t|$ on the remaining compact region, and \eqref{eq:tame} supplies the exterior bounds.

    In Theorem~\ref{thm:tt-matrix} the Morse coordinates can be chosen holomorphically in $t$.
    After translating a center to the origin write the Taylor remainder after the constant term as $\tfrac12 z^T B(z,t)z$ with $B$ holomorphic and symmetric.
    A constant linear change makes $B$ the identity at the reference center.
    The convergent matrix square root near the identity then gives the coordinates $w=B(z,t)^{1/2}z$.
    Shrinking the chart gives disjoint balls of fixed radius.
    The bounds on the local K\"ahler potentials and the lower bounds on the metrics are uniform there.
    Consequently a single cutoff radius works in the metric change, and the modified metrics have the same uniform gap estimate with a possibly smaller constant.
    The diagonalizing maps $L$ and their inverses are uniformly bounded and need not be differentiated.
    The annuli stay a fixed distance from the centers.
    The Gaussian argument thus gives, for some $c_2>0$,
    \begin{equation}\label{eq:uniform-values}
        \sup_{t\in K'}|R(r,t)|\le C e^{-c_2r}.
    \end{equation}

    \medskip
    \noindent\emph{The form domain for a moving potential.}
    We return to the original metric on $M$, so that all the Laplacians act on the same $L^2$ space.
    Let $s=\log r$ and denote by $D$ either $\partial_s$ or a derivative with respect to a real parameter on $S$.
    To estimate $D^2R$, we shall differentiate the resolvent of the rescaled Laplacian.
    By \eqref{eq:witten} the rescaled Laplacian is
    \begin{equation*}
        A_{r,t}=2r^{-1}\Delta_{r,t}
        =r^{-1}\Delta_d+r|d\Phi_t|^2+\mathscr H_{\Phi_t}.
    \end{equation*}
    Denote its quadratic form by $a_{r,t}$ and the form of $\Delta_d$ by $\mathfrak q_d$.
    Equip the form domain with the norm
    \begin{equation*}
        \|u\|_{r,t}^2=r^{-1}\mathfrak q_d(u)+r\||d\Phi_t|u\|^2+\|u\|^2 .
    \end{equation*}
    The bound $|\mathscr H_{\Phi_t}|\le C(1+|d\Phi_t|^2)$ gives, for fixed sufficiently large $b$ and all large $r$,
    \begin{equation}\label{eq:form-equivalence}
        a_{r,t}(u,u)+b\|u\|^2\asymp\|u\|_{r,t}^2
    \end{equation}
    with uniform constants.
    This holds first on compactly supported forms.
    Cutoff and local smoothing as in Section~\ref{subsec:metric} identify the completed domain with the domain of $\mathfrak q_d$ subject to $|d\Phi_t|u\in L^2$.

    Along short parameter segments the derivative assumption and Gronwall's inequality give
    \begin{equation*}
        1+|d\Phi_{t'}(z)|\asymp1+|d\Phi_t(z)|
    \end{equation*}
    uniformly in $z$.
    Here $|d\Phi_t|$ is a fixed multiple of $|df_t|$ by holomorphicity.
    Hence the form domain is locally constant as a set.
    Fix a center $(r,t)$ for differentiation and denote this domain with the norm at the center by $\mathcal V$, with dual $\mathcal V^*$.
    The parameter and mixed derivative bounds give
    \begin{equation*}
        \bigl|\partial_t^\alpha (|d\Phi_t|^2)\bigr|+
        |\partial_t^\alpha\mathscr H_{\Phi_t}|
        \le C_\alpha(1+|d\Phi_t|^2),\qquad |\alpha|\le3,
    \end{equation*}
    where the multi-index denotes real derivatives.
    The third derivatives control the second order Taylor remainder in the norm of operators from $\mathcal V$ to $\mathcal V^*$ by the preceding weight comparison.
    Scale derivatives act only on $r^{\pm1}$.
    Thus the form operators are twice differentiable, and at the center, for $j=1,2$,
    \begin{align*}
        |D^j a_{r,t}(u,v)|
        &\le Cr^{-1}\mathfrak q_d(u)^{1/2}\mathfrak q_d(v)^{1/2}
        +Cr\int_M(1+|d\Phi_t|^2)|u|\,|v|\,dV\\
        &\le C' r\|u\|_{r,t}\|v\|_{r,t}.
    \end{align*}

    \medskip
    \noindent\emph{Derivatives of the projection.}
    For $|\lambda|=c_1$ put $T_\lambda=(A_{r,t}-\lambda)^{-1}$.
    By \eqref{eq:form-equivalence} and the spectral theorem,
    \begin{equation*}
        \|T_\lambda\|_{\mathcal V^*\to\mathcal V}
        \le C\sup_{\nu\in\{0\}\cup[2c_1,\infty)}
        \frac{\nu+b}{|\nu-\lambda|}\le C'.
    \end{equation*}
    Indeed this is the $L^2$ bound after placing $(A_{r,t}+b)^{1/2}$ on both sides of the resolvent.
    Write $A=A_{r,t}$ as a form operator.
    Differentiating the inverse between the fixed spaces gives
    \begin{align*}
        D T_\lambda&=-T_\lambda(DA)T_\lambda,\\
        D^2 T_\lambda&=2T_\lambda(DA)T_\lambda(DA)T_\lambda
        -T_\lambda(D^2A)T_\lambda .
    \end{align*}
    Integrate on the positively oriented circle and use $\mathcal V\hookrightarrow L^2\hookrightarrow\mathcal V^*$ to obtain
    \begin{equation*}
        \Pi_{r,t}=-\frac{1}{2\pi i}\int_{|\lambda|=c_1}T_\lambda\,d\lambda,
        \qquad \|D^j\Pi_{r,t}\|_{L^2\to L^2}\le C_j r^j,\quad j=1,2 .
    \end{equation*}
    This argument fixes only the form domain and allows the operator domain to vary.

    In \eqref{eq:compact-representative} choose cutoffs of fixed radius in the gradient coordinates and write $\Gamma_k$ for the resulting closed representative of the $k$th evaluation vector.
    Use fixed ambient coordinates and include the coefficient of the volume form in the numerator.
    The denominators $w_j$ stay away from zero on the supports of the respective cutoff derivatives.
    The forms $\Gamma_k$ and their derivatives through order two thus have uniformly bounded $L^2$ norms.
    Since
    \begin{equation*}
        (G_r)_{ij}=\langle\Pi_{r,t}\Gamma_i,\Pi_{r,t}\Gamma_j\rangle,
    \end{equation*}
    the product rule gives $\sup_{K'}|D^2R(r,t)|\le Cr^{n+2}$.

    \medskip
    \noindent\emph{First derivatives of the error.}
    Take an entry $u$ of $R$ and a segment of length $\delta$ in the direction $D$ starting over $K$.
    For small $\delta$ the segment stays over $K'$ with scale between $r/2$ and $2r$.
    Taylor's formula and \eqref{eq:uniform-values} give
    \begin{equation*}
        |Du|\le 2Ce^{-c_2r/2}/\delta+\tfrac12 C'\delta r^{n+2}.
    \end{equation*}
    Choosing $\delta=e^{-c_2r/4}$ gives an exponential bound for every such derivative.
    Since $\partial_s=r\partial_r$, a finite cover proves \eqref{eq:exponential} and hence the stated expansion.
\end{proof}

It follows from the formula for the Chern connection in Section~\ref{sec:prelim} that $D_\tau$ converges to $D_\infty$ along $S$ with an exponentially small error.
If we also regard $\tau$ as a holomorphic variable in the fixed Jacobi frame, the factor $r^{-n}$ contributes $-\tfrac n2\,d\tau/\tau$ to the Chern connection.
By \eqref{eq:exponential}, the coefficient of $d\tau/\tau$ in the remaining error is exponentially small.
We emphasize that these estimates concern the inner products of cohomology classes.
The harmonic representatives themselves depend on the choice of the K\"ahler metric.

\subsection{The Frobenius structure from the diagonal limit}

\begin{crl}\label{cor:morse-frobenius}
    Let $F:M\times S\to\mathbb C$ be holomorphic with labeled Morse critical points $p_k(t)$ over a parameter chart $S$.
    Use $u_k=f_t(p_k)$ and the complex Hessian determinants $h_k$ in a holomorphic volume frame near the critical set.
    Let $\eta_\infty$ be the bilinear pairing with Gram entries $h_k^{-1}$ on the diagonal, and let $D_\infty=d-\tfrac12\operatorname{diag}(d\log h_k)$ and $C_0=\operatorname{diag}(du_k)$ in this frame.
    Choose local square roots of $h_k$ and constants $b_k\ne0$, and write $\zeta_0$ for the section with components $b_k\sqrt{h_k}$.
    Write $\circ,g^{\rm F},E$ for the product, metric, and Euler field of Theorem~\ref{thm:frobenius} for $D_0=D_\infty$, $\eta_0=\eta_\infty$, $U=-\operatorname{diag}(u_k)$, and $V=0$.

    Assume the Kodaira--Spencer map $X\mapsto[Xf_t]$ is an isomorphism.
    Then $\zeta_0$ is primitive, the functions $u_k$ are local coordinates, and in these coordinates
    \begin{equation*}
        g^{\rm F}=\sum_k b_k^2\,du_k^2,\qquad
        \partial_{u_j}\circ\partial_{u_k}=-\delta_{jk}\partial_{u_k},
        \qquad E=\sum_k u_k\partial_{u_k}.
    \end{equation*}
    The charge is zero.
\end{crl}

\begin{proof}
    The components of the Kodaira--Spencer map in the evaluation frame are $du_k$, so the functions $u_k$ give a local coordinate chart.
    By \eqref{eq:chern-sc} the section $\zeta_0$ with entries $b_k\sqrt{h_k}$ is $D_\infty$-parallel, and its evaluation components are nonzero.
    The period map is therefore invertible.
    The displayed formulas follow by substitution into Theorem~\ref{thm:frobenius}, and $V=0$ gives charge zero.
\end{proof}

With the choices of Corollary~\ref{cor:morse-frobenius}, a potential in the coordinates $u_k$ is $-\sum_k b_k^2u_k^3/6$.
The pullbacks of $g_\infty$ and $\kappa_\infty$ by the period map of $\zeta_0$ are constant in these coordinates, with Hermitian Gram entries $|b_k|^2$ on the diagonal.
Write $D^{\rm F}$ for the Chern connection of this Hermitian metric and $C^{\rm F}_XY=-X\circ Y$ for the pulled-back Higgs field.
The connection is flat and $C^{\rm F}$ and its adjoint are diagonal, which gives \eqref{eq:ttstar-eq}.
Thus in this model the same tangent bundle carries a flat complex-bilinear Frobenius metric and a Hermitian $tt^*$ metric, with their relation induced by $\kappa_\infty$.
The diagonal model also satisfies the CDV conditions of \cite[Definition 4.6]{Her} with grading endomorphism $Q=0$.
The diagonal endomorphism $U=-\operatorname{diag}(u_k)$ in the evaluation frame satisfies $D_\infty^{1,0}U=-C_0$ and $[U,\kappa_\infty U\kappa_\infty]=0$.
For the Euler field $E$ of the corollary, $D^{\rm F}_E-\mathcal L_E=I$ on tangent fields, and the unit is $D^{\rm F}$-parallel.

The Hermitian compatibility in this construction uses the explicit diagonal model.
For a different boundary Frobenius structure, the three tests in Proposition~\ref{prop:cdv} involve its own primitive section and grading.

\section{Comparison, descent and further questions}\label{sec:examples}

\subsection{Comparison of the two limiting connections}\label{subsec:connection-comparison}

In Sections~\ref{sec:LG} and~\ref{sec:holim} we obtained two flat holomorphic connections by studying the dependence of the $tt^*$ metric on the parameter $\tau$.
One is the connection $D_0$ obtained by first letting $\sigma$ tend to zero and then letting $\tau$ tend to zero.
The other is the Chern connection $D_\infty$ of the normalized semi-classical metric.
Suppose that the two connections are defined on the same Jacobi bundle over an open subset of the Morse locus.
Do these two limiting procedures give rise to the same connection?

Recall that on the Morse locus the Jacobi bundle is locally a direct sum of line bundles, each of which corresponds to a critical point of $f_t$.
In the evaluation frame the connection $D_\infty$ preserves each of these lines.
It turns out that this property, together with the parallelism of the residue pairing, determines $D_\infty$ uniquely.

\begin{prop}\label{prop:connection-comparison}
    On a labeled Morse chart, write $h_k$ for the Hessian determinant at $p_k$, $L_k$ for the corresponding evaluation line in the Jacobi bundle, and $\eta_\infty$ for the pairing with Gram matrix $\operatorname{diag}(h_k^{-1})$.
    Let $D_0$ be the boundary connection on this bundle in the Jacobi identification, and put $D_\infty=d-\tfrac12\operatorname{diag}(dh_k/h_k)$ in the evaluation frame.

    The identity $D_0=D_\infty$ holds if and only if $D_0\eta_\infty=0$ and $D_0$ preserves each line $L_k$.
\end{prop}

\begin{proof}
    The displayed formula for $D_\infty$ preserves the lines and the pairing.
    Conversely, write $e_k$ for the $k$th evaluation vector.
    If $D_0$ preserves $L_k$, write $D_0e_k=\theta_k e_k$.
    Parallelism of $\eta_\infty$ gives
    \begin{equation*}
        d(h_k^{-1})
        =d\bigl(\eta_\infty(e_k,e_k)\bigr)
        =2\theta_k h_k^{-1}.
    \end{equation*}
    Thus $\theta_k=-\tfrac12\,dh_k/h_k$ for every $k$, which gives the claimed identity.
\end{proof}

In the situation of Theorem~\ref{thm:weighted-boundary}, the pairing $\eta_0$ coincides with $\eta_\infty$ on the Morse locus and is parallel with respect to $D_0$.
Thus it suffices to determine whether $D_0$ preserves the individual summands of the Jacobi bundle.
When there is only one critical point, this condition is automatically satisfied.
We illustrate the difference between the two cases by considering quadratic and cubic polynomials.

\subsection{Quadratic potentials}

Suppose $f_t(z)=\tfrac12 z^TA_tz+b_t^Tz+c_t$, with holomorphic coefficients and with $A_t$ symmetric and invertible.
Write $p(t)$ for its unique critical point, $u(t)=f_t(p(t))$ for the critical value, and $h(t)=\det A_t$ for the Hessian determinant.
After translation to $p(t)$ and a unitary change of coordinates, the nonconstant part of $\tau f_t$ at positive real scale is the quadratic model of \eqref{eq:gaussian}.
The model norm \eqref{eq:gaussian-norm} and unitary rotation of the scale give the exact Gram entry in the evaluation frame,
\begin{equation*}
    (2\pi)^n|\tau|^{-n}|h(t)|^{-1}.
\end{equation*}
Thus $D_\tau=D_\infty$ along $S$ for every $\tau\ne0$.
The normalized Higgs field is $du$, with adjoint $d\bar u$, so the connection along $S$ extends as the flat family
\begin{equation*}
    \mathscr D_{\tau,\sigma}=D_\infty+\tau\,du+\sigma\,d\bar u.
\end{equation*}
In a $D_\infty$-parallel frame the section with value $a$ at $t_0$ is
\begin{equation*}
    a\exp\bigl(-\tau(u-u(t_0))-\sigma(\bar u-\bar u(t_0))\bigr).
\end{equation*}
The formula gives the limits in \eqref{eq:double-limit} for this family.
When $u$ is a local coordinate and $a\ne0$, the limiting section is primitive.
The boundary connection preserves the normalized residue pairing $h^{-1}$ and the unique evaluation line.
Thus it agrees with $D_\infty$, as in Proposition~\ref{prop:connection-comparison}.

\subsection{The cubic unfolding}\label{subsec:cubic-boundary}

We next consider the universal unfolding $f_{u,v}(z)=z^3/3+uz+v$.
For $u\ne0$ there are two Morse critical points, which coalesce at the origin when $u=0$.
In order to compute the holomorphic boundary also at $u=0$, we use the polynomial frame $(dz,z\,dz)$ of the Jacobi bundle.
Denote by $G_\tau(u)$ the Gram matrix of the harmonic metric in this frame.
It is independent of $v$, since the addition of a constant to the superpotential does not change the twisted differential.

By applying the unitary map $S_{\tau/r}$, we may assume that $\tau=r>0$.
Making the change of variables $z=r^{-1/3}y$, we obtain
\begin{equation}\label{eq:cubic-scaling}
    G_\tau(u)=B_r\,G_1(r^{2/3}u)\,B_r,\qquad
    B_r=\operatorname{diag}(r^{-1/3},r^{-2/3}).
\end{equation}
Indeed, the transformed potential is $y^3/3+r^{2/3}uy+rv$ and the $L^2$ norm of one-forms is invariant under the Euclidean dilation.
The powers in $B_r$ come from pulling back $dz$ and $z\,dz$.

By the proof of Theorem~\ref{thm:A}, $G_1$ is real analytic in a neighborhood of $u=0$.
The smallest weight of the deformation parameters is $2/3$, whereas the largest difference between the weights of the basis elements is $1/3$.
Hence, by Theorem~\ref{thm:weighted}, no term in the Chern matrix has a nonzero limit.
Indeed, writing $r=(\tau\sigma)^{1/2}$, we see that differentiation with respect to $u$ introduces a factor $r^{2/3}$, while conjugation by the diagonal matrix $B_r$ contributes at most a factor $|r|^{-1/3}$ in norm.
Denoting the continued Gram matrix by $G_{\tau,\sigma}$, we obtain
\begin{equation*}
    D_{\tau,\sigma}-d=O(|r|^{1/3}),\qquad
    \sigma C_0^{\dagger_{G_{\tau,\sigma}}}=O(|\sigma|\,|r|^{-2/3}).
\end{equation*}
Both estimates hold with one base derivative and tend to zero at fixed $\tau\ne0$.
Hence $D_0=d$.

In the polynomial frame, let $\eta_0$ be the normalized residue pairing with matrix $\left(\begin{smallmatrix}0&1\\1&0\end{smallmatrix}\right)$.
Indeed, for any polynomial $A$, the sum of the simple residues of $A\,dz/(z^2+u)$ is the coefficient of $z$ in the remainder of $A$ modulo $z^2+u$.
This expression extends holomorphically across $u=0$.
The Higgs components are $C_{0,v}=I$ and $C_{0,u}=m_z=\left(\begin{smallmatrix}0&-u\\1&0\end{smallmatrix}\right)$, where $m_z$ is multiplication by the class of $z$.
They commute, are symmetric for the residue matrix, and satisfy $\partial_v C_{0,u}=\partial_u C_{0,v}=0$.
Thus \eqref{eq:holomorphic-eq} holds with $D_0=d$.
Put $U=-m_{[f_{u,v}]}$ and $V=\operatorname{diag}(1/6,-1/6)$.
In the Jacobi ring, $[f_{u,v}]=v+\tfrac23u[z]$, so $dU+C_0=[C_0,V]$, with $du$ component $\left(\begin{smallmatrix}0&u/3\\1/3&0\end{smallmatrix}\right)$ and zero $dv$ component.
The remaining conditions in \eqref{eq:grading} follow from the constancy of $V$, the commutation of multiplication operators, and the residue matrix.
For $\zeta_0=\mathbf 1$, the period map sends $\partial_v$ and $\partial_u$ to the negatives of the two frame vectors, so $\zeta_0$ is primitive throughout.
Since $V\mathbf 1=\tfrac16\mathbf 1$, Theorem~\ref{thm:frobenius} gives charge $1/3$ and the Euler field $\tfrac23u\partial_u+v\partial_v$.
The leading representative $dz$ is the reduction of the standard $A_2$ primitive form \cite[Section 6.1]{LLS}.
The first coefficient in a parallel family with $a=\mathbf1$ at $(0,0)$ is $-v\mathbf1-u[z]$.
Its two components are flat coordinates.
In the order $(u,v)$ the metric is $du\otimes dv+dv\otimes du$, and our signs give
\begin{equation*}
    e=-\partial_v,\qquad \partial_u\circ\partial_u=u\partial_v,\qquad
    \mathcal F(u,v)=-\frac12uv^2+\frac1{24}u^4 .
\end{equation*}

Let us now compare the two connections on the Morse locus $u\ne0$.
It suffices to compute their actions on the same section $\mathbf 1=[dz]$.
Since $D_0=d$ in the polynomial frame, we have $D_0\mathbf 1=0$.
On the other hand, the critical points satisfy $p_k^2=-u$, and $h_k=2p_k$.
Thus $d\log h_k=du/(2u)$ for both critical points.
Since the components of $\mathbf 1$ in the evaluation frame are $(1,1)$, it follows from \eqref{eq:chern-sc} that $D_\infty\mathbf 1=-\tfrac14(du/u)\,\mathbf 1$.
In particular, $D_0$ and $D_\infty$ are different even away from the locus where the critical points coalesce.

The difference can also be seen from the Frobenius metrics in the critical-value coordinates.
The metric in Corollary~\ref{cor:morse-frobenius} has constant diagonal entries, whereas the metric obtained from the boundary section $\mathbf 1$ has diagonal entries $1/h_k$.
Since $\eta_0=\eta_\infty$ on the Morse locus, Proposition~\ref{prop:connection-comparison} implies that $D_0$ does not preserve the decomposition into the two evaluation lines.

\subsection{Descent of the Frobenius structure}\label{sec:conclusion}

So far we have constructed a primitive section locally by parallel transport from a fixed point of $S$.
If $S$ is not simply connected, the resulting section may depend on the homotopy class of the path.
We now examine which of the induced structures on the tangent bundle are independent of this choice.

\begin{prop}\label{prop:descent}
    Suppose $H_0,D_0,C_0,\eta_0$ are globally defined on a connected base $S$ and satisfy the flatness and pairing hypotheses of Theorem~\ref{thm:frobenius}.
    Let $a\in H_{0,t_0}$ and suppose its parallel extension on the universal cover is primitive everywhere.
    It descends to a parallel primitive section exactly when the holonomy of $D_0$ fixes $a$.
    If holonomy preserves the line $\mathbb C a$, the product, unit and flat connection descend, and the metric descends exactly when the character on this line takes values in $\{1,-1\}$.
\end{prop}

\begin{proof}
    Let $\gamma$ be a loop based at $t_0$.
    Analytic continuation of the parallel section along $\gamma$ changes its initial value by the holonomy of $D_0$ along $\gamma$.
    This proves the first assertion.
    If the holonomy preserves $\mathbb C a$, the section and its period map are both multiplied by the same constant $\chi(\gamma)\in\mathbb C^*$.
    Substituting into the pullback formulas of Theorem~\ref{thm:frobenius}, we see that the factors cancel in the multiplication, the unit and the connection, while the metric is multiplied by $\chi(\gamma)^2$.
    Since the metric is nondegenerate, it descends if and only if $\chi(\gamma)^2=1$ for every $\gamma$.
\end{proof}

Local potentials on overlaps, expressed in the same flat coordinates, can differ by polynomials of degree at most two.
Monodromy in the scale is a separate question.
For example, the meromorphic structure connection after Theorem~\ref{thm:frobenius} has a $d\tau$ component, whereas the boundary operation of Section~\ref{sec:primitive} only extracts a family along $S$.

\subsection{Relative cohomology and other models}

Another question is how the boundary connection $D_0$ is related to the Gauss--Manin connection on the relative cohomology of an LG model.
Since $D_0$ is a connection on the Jacobi bundle, we first need to compare the Jacobi classes with relative cohomology classes.
For this purpose we consider integration over relative cycles.
For $R$ large let $M_\pm^R(t)=\{z\in M:\ \pm\operatorname{Re}f_t(z)\ge R\}$.
Write $(M,f_t^{\pm\infty})$ for the stabilized relative homotopy types of $(M,M_\pm^R(t))$ where they exist and assume the relative cohomology is locally constant.
Write $\mathcal H^\pm$ for the bundles with fibers $H^n(M,f_t^{\pm\infty};\mathbb C)$ and $\nabla^{\rm GM,\pm}$ for their Gauss--Manin connections.
After choosing a decay direction we seek a geometric comparison map $T:H_0\to\mathcal H^\pm$.
For example, to identify the residual connection one must establish
\begin{equation*}
    \nabla^{\rm GM,\pm} T=T D_0 .
\end{equation*}
Locally, any two flat bundles of the same rank can be identified by choosing parallel frames.
The question here is whether the map $T$ obtained by integration intertwines the two connections and is compatible with the pairings and analytic continuation.
For this we need to study the periods of a full basis of states.
The infinitesimal period map obtained by differentiating the single section $\zeta^{[1]}$ does not by itself give such a comparison.

It is also natural to consider LG models with Laurent polynomial superpotentials, such as the Hori--Vafa models.
On $(\mathbb C^*)^n$ we take the logarithmic volume form $\bigwedge_j dz_j/z_j$.
In logarithmic coordinates the Jacobian ideal is generated by $z_j\partial_{z_j}f_t$.
Thus we can determine explicitly whether the Kodaira--Spencer map is an isomorphism by computing the classes $[Xf_t]$ in the Milnor ring.
To apply the construction of Section~\ref{sec:primitive}, we still have to identify the bundles for different scales, establish the existence of a boundary preserving the residue pairing and find a parallel section representing a unit.
For a Laurent polynomial the weighted dilation used in Section~\ref{sec:LG} may no longer be available.

\begin{ex}[A Laurent potential]\label{ex:laurent}
    On $M=\mathbb C^*$ take $f_{x,v}(z)=z+x/z+v$ with $x\ne0$ and $\Omega=dz/z$.
    The critical points are $p_\pm=\pm\sqrt{x}$ and the Hessians in the logarithmic variable are $2p_\pm$.
    The ring has basis $(1,z)$ and relation $z^2=x$.
    For the logarithmic parameter direction $x\partial_x$ and the constant direction $\partial_v$, the Kodaira--Spencer classes are $z$ and $1$.
    Direct evaluation gives
    \begin{equation*}
        C_0=I\,dv+\begin{pmatrix}0&x\\1&0\end{pmatrix}\frac{dx}{x},
        \qquad \eta_0=\begin{pmatrix}0&1\\1&0\end{pmatrix}.
    \end{equation*}
    Thus $d+\tau C_0$ in this frame is a global flat pencil on $\mathbb C^*\times\mathbb C$, and $\mathbf1$ is primitive for $d$.
    The critical points exchange around $x=0$, yet this pencil and its pullback are single valued.
    Here $D_\infty\mathbf1=-\tfrac14(dx/x)\mathbf1$.
    Identifying a pencil coming from a harmonic boundary would require a separate small-scale analysis.
\end{ex}

In the above example we can construct a flat pencil directly from the Milnor ring.
It remains to determine whether the same pencil is obtained by taking the holomorphic limit of the $tt^*$ connection.
The cubic example also shows why the semi-classical limit alone cannot settle this question.
At large scale the limiting connection preserves the decomposition of the Jacobi bundle according to the critical points.
At the holomorphic boundary, even when the residue pairing is parallel, the corresponding decomposition need not be preserved.
By Proposition~\ref{prop:connection-comparison}, the two connections then coincide if and only if each of the critical-point lines is preserved by $D_0$.

\end{document}